\documentclass[final,hidelinks,onefignum,onetabnum]{siamart251216}

\usepackage{lipsum}
\usepackage{amsfonts}
\usepackage{graphicx}
\usepackage{epstopdf}
\usepackage{algorithmic}
\ifpdf
  \DeclareGraphicsExtensions{.eps,.pdf,.png,.jpg}
\else
  \DeclareGraphicsExtensions{.eps}
\fi

\newsiamremark{remark}{Remark}
\newsiamremark{hypothesis}{Hypothesis}
\crefname{hypothesis}{Hypothesis}{Hypotheses}
\newsiamthm{claim}{Claim}
\newsiamremark{fact}{Fact}
\crefname{fact}{Fact}{Facts}

\headers{Hybrid Riemannian Gradient Tracking}{E. Sahinoglu, Z. Cai and S. Shahrampour}

\title{Hybrid Riemannian Gradient Tracking for Decentralized Geodesically Convex Optimization\thanks{\textbf{Funding:} This work is supported in part by NSF Award ECCS-2240788 as well as NSF CAREER Award ECCS-2442321.}}

\author{Emre Sahinoglu\thanks{Department of Mechanical and Industrial Engineering, Northeastern University, Boston, MA 
  (\email{sahinoglu.m@northeastern.edu}, \url{https://emreesahinoglu.github.io/}).} \and
  Zhanyuan Cai\thanks{Department of Mechanical and Industrial Engineering, Northeastern University, Boston, MA 
  (\email{cai.zha@northeastern.edu}).}
\and Shahin Shahrampour\thanks{Department of Mechanical and Industrial Engineering, Northeastern University, Boston, MA 
  (\email{s.shahrampour@northeastern.edu}).}
}

\usepackage{amsopn}

\theoremstyle{plain}
\theoremstyle{definition}
\newtheorem{assumption}[theorem]{Assumption}
\theoremstyle{remark}

\usepackage{amsmath}
\DeclareMathOperator*{\argmin}{arg\,min} 

\usepackage{algorithm}
\usepackage{algorithmic}
\usepackage{tabularx}
\usepackage{booktabs}
\usepackage{subcaption} 
\usepackage[normalem]{ulem}

\newcommand{\man}{\mathcal{M}}

\newcommand{\tansp}[1]{T_{#1} \man}

\newcommand{\ptg}[2]{\Gamma^{#2}_{#1}}

\newcommand{\rgrad}[1]{\mathrm{grad} #1}
\newcommand{\projtan}[1]{\mathrm{Proj}^T_{#1}}

\newcommand{\expm}[1]{\mathrm{Exp}_{#1}}

\newcommand{\logm}[1]{\mathrm{Log}_{#1}}

\newcommand{\tansppd}[1]{T_{#1} \mathbb D^2}

\newcommand{\Lamb}{L_{\mathrm{amb}}}
\newcommand{\Lexp}{L_{\mathrm{Exp}}}

\ifpdf
\hypersetup{
  pdftitle={Hybrid Riemannian Gradient Tracking},
  pdfauthor={E. Sahinoglu, Z. Cai, S. Shahrampour}
}
\fi

\newif\ifrevact
\revactfalse

\begin{document}

\maketitle

\begin{abstract}
We study deterministic decentralized optimization of a smooth geodesically convex aggregate objective over 
a general class of isometrically embedded Riemannian manifolds under local geometric regularity.
The central challenge is that exact decentralized methods rely heavily on linear operations at both the algorithmic and analytical levels, whereas manifolds do not admit a common global linear structure. We introduce Hybrid Riemannian Gradient Tracking (H-RGT), which stores and communicates first-order tracking variables in the ambient Euclidean space while preserving intrinsic consensus and manifold-valued decision updates. This architecture avoids vector transport in the tracking recursion, ambient averaging and nearest-point projection of the primal variables, and any requirement that the local objectives admit ambient extensions. In the analysis, we use ambient smoothness and develop a unified objective--network Lyapunov framework that does not rely on a tractable centralized trajectory. With fixed step sizes, H-RGT converges linearly to exact optimality and consensus under aggregate strong geodesic convexity and achieves an $\mathcal{O}(1/t)$ bound on the last-iterate objective gap of each agent under aggregate geodesic convexity. In both regimes, geodesic convexity is required only of the aggregate objective, while individual local objectives may be geodesically nonconvex.

\end{abstract}



\section{Introduction}

Many optimization problems arising in data analysis, estimation, and machine learning involve decision variables with nonlinear geometric structure, including orthogonal matrices, subspaces, rotations, and symmetric positive-definite matrices \cite{edelman1998geometry,hartley2013rotation,pennec2006riemannian}. Riemannian optimization treats these constraints as smooth manifolds and exploits their geometric structure to construct first-order methods whose iterates remain feasible. In distributed applications, however, the data, measurements, or computational resources defining the objective may be spread across agents that communicate only locally. Motivated by this setting, we consider a network of $n$ agents that cooperatively solves
\begin{equation}
\label{eq:global-problem}
\min_{x\in\man} f(x):=\frac{1}{n}\sum_{i=1}^n f_i(x),    
\end{equation}
where agent $i$ accesses only its local objective $f_i:\man\to\mathbb{R}$ and exchanges information with its neighbors over a connected network. Our goal is an exact decentralized method whose primal iterates remain on $\man$ and whose convergence guarantees require geodesic convexity (g-convexity) only of the aggregate objective $f$, allowing the heterogeneous local objectives $f_i$ to remain nonconvex. 

Exact decentralized optimization in Euclidean spaces relies fundamentally on a common linear structure: gradient-tracking methods linearly mix auxiliary variables, form differences between successive local gradients, and exploit affine identities involving network averages \cite{nedic2017achieving,qu2017harnessing,shi2015extra,yuan2018exact}. These operations cannot be transferred directly to a Riemannian manifold because gradients evaluated at different points belong to different tangent spaces, primal variables cannot generally be averaged through globally valid linear operations, and the tangent spaces themselves vary along the iterates \cite{absil2008optimization,boumal2023introduction,sarlette2009consensus,tron2012riemannian}. Consequently, the difficulty is not merely to modify a Euclidean update so that it remains feasible, but to construct a mechanism that tracks aggregate first-order information while respecting the nonlinear geometry of the decision variables.

Existing decentralized Riemannian methods address this loss of linear structure through manifold-specific constructions, ambient primal averaging followed by projection, or intrinsic comparisons across tangent spaces. These approaches exploit special geometry, rely on extrinsic primal operations, or introduce transport-dependent geometric effects. They therefore face a recurring tradeoff among manifold generality, intrinsic primal dynamics, tractable first-order information exchange, and sharp deterministic convergence guarantees. To the best of our knowledge, none simultaneously provides intrinsic primal dynamics, a transport-free tracking mechanism, and deterministic last-iterate guarantees under aggregate g-convexity and strong g-convexity.

The nonlinear geometry also creates a distinct analytical obstruction. In Euclidean gradient tracking, the network average of the local iterates often follows a tractable inexact centralized recursion, which permits the optimization and network dynamics to be analyzed around a common trajectory \cite{nedic2017achieving,qu2017harnessing}. For intrinsic manifold-valued updates, however, the Fr\'echet mean is generally neither preserved by consensus nor governed by an affine recursion \cite{tron2012riemannian,sahinoglu2025decentralized}. Moreover, because the local gradients are evaluated at different iterates, their average cannot generally be identified with $\rgrad f$ evaluated at a common network iterate. The analysis must therefore relate the directions applied at the individual agents directly to the aggregate gradients at their respective iterates and simultaneously control objective progress, consensus disagreement, and tracking disagreement. This coupling is delicate when the local objectives $f_i$ may be nonconvex and geodesic convexity is imposed only on their average. These observations suggest separating the linear structure needed to track first-order information from the nonlinear geometry governing the primal variables.

We address the algorithmic, geometric, and analytical challenges described above through the following contributions.

\begin{itemize}
\item \textbf{Hybrid ambient--intrinsic gradient tracking.} We introduce Hybrid Riemannian Gradient Tracking (H-RGT), which stores and linearly mixes tracking variables in a common linear space while keeping consensus and primal updates intrinsic. For isometrically embedded manifolds, the ambient Euclidean space serves as this linear space, and the tracker is projected onto the current tangent space only for the primal update. This construction eliminates vector transport from tracker communication without ambient primal averaging, nearest-point projection, or ambient extensions of the local objectives. The resulting recursion preserves the exact network-average tracking identity at every iteration, as shown in Section~\ref{subsec:tracking-errors}.

\item \textbf{Geometric and objective--network analysis.} We establish the geometric mechanisms controlling the hybrid representation and develop an analysis without a tractable centralized trajectory. Lemma~\ref{lem:ambient-smoothness} derives the ambient smoothness relation required by the tracking recursion from intrinsic smoothness and embedding regularity, while Proposition~\ref{prop:projected-tracker} shows that the discrepancy between the projected tracking directions and the aggregate gradients is controlled by the tracking and consensus errors. Building on these estimates, Theorem~\ref{thm:joint-lyapunov} establishes a unified objective--network Lyapunov dissipation inequality that controls objective progress, ambient tracking disagreement, and manifold consensus disagreement in both convergence regimes.

\item \textbf{Sharp deterministic convergence guarantees.} We establish nonasymptotic guarantees under convexity assumptions imposed only on the aggregate objective. Theorem~\ref{thm:linear-convergence} proves linear convergence to exact optimality and consensus under aggregate strong geodesic convexity, while Theorem~\ref{thm:sublinear-convergence} establishes an agentwise last-iterate convergence rate of $\mathcal{O}(1/t)$ under aggregate geodesic convexity. These guarantees have the same iteration-order dependence as centralized Riemannian gradient methods, although the admissible step sizes depend on the network topology and geometric regularity parameters. In both regimes, the individual local objectives may remain nonconvex.
\end{itemize}

\noindent \subsection{Related Work}
The literature most closely related to H-RGT spans exact decentralized optimization in Euclidean spaces, centralized Riemannian optimization, and decentralized methods for manifold-valued variables. We review these strands below and clarify how each relates to the design and analysis of H-RGT.

\smallskip
\noindent\emph{Exact decentralized optimization in Euclidean spaces.} Early distributed subgradient and dual-averaging methods established convergence for convex objectives, with diminishing-step schemes attaining vanishing error \cite{nedic2010constrained,duchi2011dual}. With constant step sizes, however, distributed subgradient and gradient methods generally incur a nonvanishing residual error \cite{nedic2009distributed,yuan2016convergence}. Exact first-order methods such as EXTRA, gradient tracking, and NIDS eliminate this steady-state bias through correction or dynamic tracking mechanisms while retaining constant step sizes \cite{shi2015extra,qu2017harnessing,li2019decentralized}. Gradient-tracking variants extend to directed and time-varying networks \cite{nedic2017achieving,pu2020push}, while accelerated and optimal schemes improve computation and communication complexities \cite{li2024accelerated,song2024optimal}. This literature provides the principal Euclidean benchmark for exact decentralized optimization and motivates the gradient-tracking mechanism underlying H-RGT.

\smallskip\noindent\emph{Riemannian optimization and consensus.} Centralized Riemannian gradient methods attain an \(\mathcal{O}(1/t)\) convergence rate for smooth g-convex objectives and linear convergence for smooth strongly g-convex objectives on Hadamard manifolds \cite{zhang2016first}, with subsequent work developing estimate-sequence and accelerated variants \cite{zhang2018estimate,kim2022accelerated}. In parallel, intrinsic averaging and consensus have been developed through results on existence and uniqueness of Riemannian centers of mass \cite{karcher1977riemannian,afsari2011riemannian}, gradient-descent computation of these means \cite{afsari2013convergence}, and distributed consensus dynamics on homogeneous or bounded-curvature manifolds \cite{sarlette2009consensus,tron2012riemannian}. While centralized Riemannian gradient methods provide the convergence benchmarks for H-RGT, the consensus-contraction estimate in \cite{sahinoglu2025decentralized} is a key ingredient in our decentralized convergence analysis.

\smallskip\noindent\emph{Specialized and projected decentralized Riemannian methods.} Existing methods often gain tractability by exploiting special manifold structure or ambient embeddings. On the Stiefel manifold, gradient-tracking methods use the induced arithmetic mean to characterize consensus, together with explicit tangent projections and retractions \cite{chen2021decentralized, zhao2026distributed}. For compact embedded submanifolds, projection-based consensus and optimization rely on ambient primal mixing followed by nearest-point projection \cite{hu2023achieving,deng2023decentralized}, with extensions to proximal gradient tracking for composite objectives \cite{wang2025decentralized} and stochastic recursive-momentum schemes \cite{deng2025decentralized}. These embedded-submanifold analyses typically require proximal smoothness and tubular-neighborhood control to ensure that the projection remains well defined. More recent variants reduce multi-step consensus to a single step and incorporate communication compression \cite{hu2024improving}, while quantized gradient tracking permits off-manifold iterates without exact projection or retraction \cite{chen2025decentralized}. In contrast, H-RGT uses the ambient space only for gradient tracking while preserving intrinsic consensus and manifold-valued primal updates.

\begin{table}[t]
\centering
\caption{\small Comparison of decentralized Riemannian optimization methods. Rates are not directly comparable across objective models and convergence criteria. SC: sectional curvature; SFF: second fundamental form; GT: gradient tracking; PT: parallel transport; WFM: weighted Fr\'echet mean; NC: nonconvex.}
\label{tab:comparison}
\renewcommand{\arraystretch}{1.2}
\setlength{\tabcolsep}{2.5pt}
\footnotesize
\begin{tabularx}{\textwidth}{@{}>{\raggedright\arraybackslash}p{1.89cm}>{\raggedright\arraybackslash}p{1.71cm}>{\raggedright\arraybackslash}p{1.79cm}>{\raggedright\arraybackslash}p{2.5cm}>{\raggedright\arraybackslash}p{2.36cm}>{\raggedright\arraybackslash}X@{}}
\toprule
Method & Manifold/ Geometry & Primal consensus & First-order mechanism & Oracle and objective & Convergence guarantee \\
\midrule
Riemannian GT \cite{shah2017distributed} & Bounded SC & Intrinsic & GT with PT, diminishing step & Det./Stoch.; each $f_i$ g-convex  & Asymptotic  \\
DRGTA \cite{chen2021decentralized} & Stiefel manifold & Ambient, retraction & Ambient GT & Det.; smooth NC & $\mathcal{O}(1/T)$ stationarity \\
DRSGT \cite{zhao2026distributed} & Stiefel manifold & Ambient, retraction  & Ambient GT, increasing batch & Stoch.; smooth NC & $\mathcal{O}(1/T)$ stationarity  \\
DPRGT \cite{deng2023decentralized} & Compact embedded &  Ambient, projection & Ambient GT & Det.; smooth NC & $\mathcal{O}(1/T)$ stationarity \\
Q-RGT \cite{chen2025decentralized} & Compact embedded  & Ambient, off-manifold & Quantized GT & Quantized Det.; smooth NC & $\mathcal{O}(1/T)$ stationarity \\
Riemannian diffusion \cite{wang2025distributed} & Bounded SC & Intrinsic (Log--Exp) & R-SGD, fixed step & Stoch.; agg. local PL & Linear to nbd. \\
Riemannian diffusion \cite{nguyen2026intrinsic} & Bounded SC & Intrinsic (Log--Exp) & R-SGD, diminishing step & Stoch.; each $f_i$ g-convex & $\mathcal{O}(\log T/\sqrt{T})$ erg. opt. gap \\
Riemannian GD \cite{nguyen2026finite} & Bounded SC & Intrinsic (exact WFM) & R-(S)GD, diminishing step & Det./Stoch.; each $f_i$ g-convex & $\mathcal{O}(\log T/\sqrt{T})$ erg. opt. gap \\
\midrule
\textbf{H-RGT (g-convex)} & Bounded SC and SFF & Intrinsic (Log--Exp) & Ambient GT, fixed step & Det.; smooth, agg. g-convex &Last-iter. $\mathcal{O}(\frac1t)$  opt. gap \\
\textbf{H-RGT (str. g-convex)} & Bounded SC and SFF & Intrinsic (Log--Exp) & Ambient GT, fixed step & Det.; smooth, agg. str. g-convex& Exact linear opt. gap\\
\bottomrule
\end{tabularx}
\vspace{-6pt}
\end{table}

\smallskip\noindent\emph{Intrinsic decentralized Riemannian methods.} Existing intrinsic decentralized methods avoid ambient primal averaging, but available results do not simultaneously provide transport-free tracking and nonasymptotic guarantees in the deterministic g-convex regime. Early intrinsic gradient-tracking methods rely on parallel transport and diminishing step sizes, yielding asymptotic guarantees under g-convexity \cite{shah2017distributed}. Fixed-step Riemannian diffusion yields stationarity guarantees and linear convergence under a local Polyak--{\L}ojasiewicz (PL) condition, both up to residual errors \cite{wang2025distributed}. Intrinsic methods with diminishing step sizes achieve ergodic guarantees under g-convex local objectives \cite{nguyen2026intrinsic,nguyen2026finite}. Related online methods address dynamic objectives, positive curvature, and strongly g-convex losses \cite{chen2024decentralized,sahinoglu2025decentralized,cai2026decentralized}. H-RGT combines intrinsic consensus with transport-free gradient tracking to establish fixed-step, last-iterate guarantees under aggregate g-convexity and strong g-convexity.

Table~\ref{tab:comparison} summarizes the structural distinctions, objective assumptions, and convergence guarantees of decentralized Riemannian methods. A distinguishing feature of H-RGT is that it recovers the convergence orders of centralized Riemannian gradient descent while allowing heterogeneous, potentially nonconvex local objectives.

\section{Preliminaries and Problem Setting}
\label{sec:preliminaries}

This section introduces the geometric notation and decentralized problem setting, states the network, geometric, trajectory, and objective assumptions, and records the ambient smoothness and intrinsic consensus estimates used in the analysis.

\subsection{Riemannian Geometry and Optimization}\label{subsec:riemannian-geometry}

We consider a smooth Riemannian manifold $\man$. For each $x\in\man$, let $\tansp{x}$ denote the tangent space, and let $\langle\cdot,\cdot\rangle_x$ and $\|\cdot\|_x$ denote the Riemannian metric and its induced norm, respectively. We write $d(x,y)$ for the Riemannian distance between $x,y\in\man$. The exponential map $\expm{x}:\tansp{x}\to\man$ maps $v\in\tansp{x}$ to the endpoint at unit time of the geodesic initialized at $(x,v)$. For points $x$ and $y$ joined by a unique minimizing geodesic, let $\logm{x}(y)\in T_x\mathcal{M}$ denote the corresponding logarithmic map satisfying $\|\logm{x}(y)\|_x=d(x,y)$. Parallel transport $\ptg{x}{y}:T_x\mathcal{M}\to T_y\mathcal{M}$ along this geodesic is a linear isometry. Throughout the analysis, these operations are used within the local regularity region introduced in Section~\ref{subsubsec:assumptions}; see, e.g., \cite{absil2008optimization,boumal2023introduction,lee2018introduction}.

For a differentiable function $h:\man\to\mathbb{R}$, its Riemannian gradient $\rgrad h(x)\in\tansp{x}$ is characterized by $\mathrm{D}h(x)[v]=\langle\rgrad h(x),v\rangle_x$ for every $v\in\tansp{x}$. Let $\mathcal{D}\subseteq\man$ be a strongly g-convex set. The function $h$ is g-convex on $\mathcal{D}$ if $h(y)\geq h(x)+\langle\rgrad h(x),\logm{x}(y)\rangle_x$ for every $x,y\in\mathcal{D}$, and it is $\mu$-strongly g-convex if $h(y)\geq h(x)+\langle\rgrad h(x),\logm{x}(y)\rangle_x+\frac{\mu}{2}d^2(x,y)$. Moreover, $h$ is $\beta$-smooth on $\mathcal{D}$ if $\|\rgrad h(y)-\ptg{x}{y}\rgrad h(x)\|_y\leq\beta d(x,y)$ for every $x,y\in\mathcal{D}$. This condition implies $h(\expm{x}(v))\leq h(x)+\langle\rgrad h(x),v\rangle_x+\frac{\beta}{2}\|v\|_x^2,$ whenever $s\mapsto\expm{x}(sv), s\in[0,1]$,  is a minimizing geodesic contained in $\mathcal{D}$ \cite{zhang2016first,boumal2023introduction}.

For the ambient-space formulation and analysis of H-RGT, we assume that \(\mathcal M\) is smoothly and isometrically embedded in \(\mathbb R^p\). We identify \(T_x\mathcal M\) with a linear subspace of \(\mathbb R^p\) and denote the corresponding orthogonal projector by \(\projtan{x}\). Let \(\mathrm{II}_x\) denote the second fundamental form, defined by the Gauss formula \(\bar{\nabla}_u v=\nabla_u v+\mathrm{II}_x(u,v)\), where \(\bar{\nabla}\) and \(\nabla\) are the Euclidean and Riemannian connections, respectively. We denote by \(\sec_x(\Pi)\) the sectional curvature of a two-dimensional subspace \(\Pi\subseteq T_x\mathcal M\) \cite{lee2018introduction, doCarmo1992Riemannian}. The second fundamental form controls the ambient variation of intrinsically parallel tangent vectors, which is central to establishing the ambient smoothness estimates used in our analysis.

For a configuration $\mathbf{x}:=(x_1,\ldots,x_n)\in\man^n$ whose Fr\'echet mean is unique, define its Fr\'echet mean and consensus error by
\begin{equation}\label{eq:consensus-error} \bar{x} := \argmin_{y\in\man}\frac{1}{2n}\sum_{i=1}^n d^2(x_i,y), \qquad C(\mathbf{x}) := \left(\sum_{i=1}^n d^2(x_i,\bar{x})\right)^{1/2}. \end{equation}

Under Assumption~\ref{ass:regularity-region}, the Fr\'echet mean is unique for all configurations considered \cite{karcher1977riemannian,afsari2011riemannian}. Since intrinsic consensus need not preserve the Fr\'echet mean, we control $C(\mathbf{x})$ directly rather than derive a recursion for $\bar{x}$ \cite{tron2012riemannian,sahinoglu2025decentralized}.

\subsection{Problem Formulation} \label{subsec:problem-formulation} We consider problem~\eqref{eq:global-problem} over a network of $n$ agents. We assume that the aggregate objective $f$ admits a global minimizer and fix an arbitrary $x^\star\in\argmin_{x\in\man}f(x)$. We denote the optimal value by $f^\star:=f(x^\star)$.
The communication topology is represented by a graph $\mathcal{G}=(\mathcal{V},\mathcal{E})$, where $\mathcal{V}:=[n]:=\{1,\ldots,n\}$ is the set of agents and $\mathcal{E}\subseteq\mathcal{V}\times\mathcal{V}$ is the set of communication links. Agent $i$ has first-order access only to $f_i$ and exchanges algorithmic variables only with agents $j$ satisfying $(i,j)\in\mathcal{E}$; hence, no agent can directly evaluate $f$ or  $\rgrad f$.

Introducing a local decision variable $x_i\in\man$ for each agent, we rewrite problem~\eqref{eq:global-problem} as \begin{equation}\label{eq:consensus-problem} \min_{x_1,\ldots,x_n\in\man}\ \frac{1}{n}\sum_{i=1}^n f_i(x_i) \qquad \text{subject to} \qquad x_1=\cdots=x_n. \end{equation} For the sequence of local iterates $\mathbf{x}_t:=(x_{1,t},\ldots,x_{n,t})\in\man^n$, our goal is to establish $C(\mathbf{x}_t)\to0$ and $f(x_{i,t})-f^\star\to0$ for every $i\in[n]$, requiring geodesic convexity only of the aggregate objective $f$; the local objectives $f_i$ may be nonconvex.

\subsection{Assumptions and Geometric Tools}

\subsubsection{Assumptions} \label{subsubsec:assumptions} 
The assumptions below ensure that the network contracts disagreement, the H-RGT trajectory remains in a region where the geometric operations are uniformly controlled, and local gradients vary smoothly along this trajectory. Convexity is imposed separately, and only on the aggregate objective, in Section~\ref{sec:main-results}.

\begin{assumption}[Communication network and mixing matrix]
\label{ass:network}
The communication graph $\mathcal G$ is fixed, connected, and undirected. The agents use a nonnegative, symmetric, and doubly stochastic matrix $W=[W_{ij}]\in\mathbb R^{n\times n}$ compatible with $\mathcal G$, that is, $W_{ij}=0$ whenever $i\neq j$ and $(i,j)\notin\mathcal E$. We assume that the eigenvalues of $W$ satisfy $ 1=\lambda_1(W)>\lambda_2(W)\geq\cdots \geq\lambda_n(W)>-1.$
\end{assumption}
Assumption~\ref{ass:network} is standard in decentralized optimization \cite{nedic2017achieving,qu2017harnessing}. Double stochasticity ensures preservation of network averages and yields $\|W-J\|_2=\sigma_2(W)$, where $J:=\frac{1}{n}\mathbf{1}\mathbf{1}^{\top}$ and $\sigma_2(W)$ denotes the second-largest singular value of $W$. By symmetry,
\[
    \sigma_2(W)=\max\{|\lambda_2(W)|,|\lambda_n(W)|\}<1,
\]
which ensures contraction of network disagreement.

\begin{assumption}[Local regularity and trajectory confinement]\label{ass:regularity-region} There exists $R>0$ such that the closed geodesic ball $B(x^\star,R):=\{x\in\man:d(x,x^\star)\leq R\}$ is compact and strongly geodesically convex. Along H-RGT, all iterates and intermediate pure-consensus points lie in $B(x^\star,R)$, all update vectors used by the H-RGT and pure-consensus steps lie in the injectivity domains of the corresponding exponential maps, and the associated update geodesics remain in $B(x^\star,R)$. Each iterate configuration $\mathbf{x}_t$ admits a unique Fr\'echet mean $\bar{x}_t\in B(x^\star,R)$. By compactness of \(B(x^\star,R)\) and smoothness of \(\mathcal M\), there exist finite lower and upper sectional-curvature bounds \(K_{\min}\leq K_{\max}\) on \(B(x^\star,R)\). If \(K_{\max}>0\), we further assume that \(R<\pi/(4\sqrt{K_{\max}})\).
\end{assumption}

Assumption~\ref{ass:regularity-region} localizes all geometric estimates to the region containing the H-RGT trajectory and its intermediate consensus constructions. Strong geodesic convexity ensures unique minimizing geodesics within $B(x^\star,R)$, so the logarithmic map and parallel transport are unambiguous \cite[Chapter~6]{lee2018introduction}, while the injectivity-domain condition allows uniform use of the exponential-map perturbation estimate in Lemma~\ref{lem:exp-perturbation}.

The additional radius restriction when \(K_{\max}>0\) ensures uniform strong g-convexity of the squared-distance functions on \(B(x^\star,R)\), which is used to establish the consensus contraction in Lemma~\ref{lem:consensus-contraction}. Moreover, compactness and smoothness of the embedding yield a uniform bound on the second fundamental form, denoted by
\begin{equation*}
C_{\mathrm{II}}:=\max\Bigl\{\|\mathrm{II}_z(v,w)\|:\ z\in B(x^\star,R),\ v,w\in T_z\mathcal M,\
\|v\|=\|w\|=1\Bigr\}.    
\end{equation*}
Bounded-trajectory assumptions are common in geodesically convex optimization, particularly in analyses using curvature-dependent comparison inequalities, whose distortion factors depend on the diameter of the working region \cite{kim2022accelerated,martinez2023accelerated,zhang2016first,zhang2018estimate}. Such localization is also natural in decentralized Riemannian optimization, where uniform geometric bounds are required to control intrinsic consensus dynamics \cite{sahinoglu2025decentralized,wang2025distributed}. In the present setting, Assumption~\ref{ass:regularity-region} allows us to separate the geometric regularity of the working region from the coupled optimization, consensus, and tracking dynamics of H-RGT. We impose trajectory confinement explicitly to focus on the latter, rather than on establishing forward invariance of the regularity region. The ball $B(x^\star,R)$ serves only as an analytical regularity region: H-RGT does not require knowledge of $x^\star$ or projection onto this ball. Although algorithmic confinement has been established for certain centralized Riemannian methods \cite{martinez2023accelerated}, its derivation for the coupled H-RGT dynamics is beyond the scope of this work.

\begin{assumption}[Objective regularity]\label{ass:objective-regularity} For every agent $i\in[n]$, the local objective $f_i:\man\to\mathbb{R}$ is continuously differentiable and $\beta_i$-smooth for some $\beta_i>0$ on $B(x^\star,R)$, that is, $\|\rgrad f_i(y)-\ptg{x}{y}\rgrad f_i(x)\|_y\leq\beta_i d(x,y)$ for all $x,y\in B(x^\star,R)$. We define $\beta:=\max_{i\in[n]}\beta_i$ and $G:=\max_{i\in[n]}\max_{x\in B(x^\star,R)}\|\rgrad f_i(x)\|_x$. \end{assumption}

Assumption~\ref{ass:objective-regularity} uses the standard parallel-transport formulation of Riemannian gradient smoothness \cite{absil2008optimization,zhang2016first}. Compactness of $B(x^\star,R)$ and continuity of the Riemannian gradients ensure that $G<\infty$, while Assumption~\ref{ass:regularity-region} guarantees that these smoothness and gradient bounds apply uniformly throughout the analysis. No geodesic convexity is imposed on the individual objectives $f_i$.

\subsubsection{Ambient Smoothness and Riemannian Consensus}\label{subsubsec:ambient-consensus} The tracker subtracts ambient representations of Riemannian gradients, whereas Assumption~\ref{ass:objective-regularity} controls their variation intrinsically after parallel transport. We first establish the ambient Lipschitz bound required by the tracking recursion and then record the contraction estimate for the intrinsic consensus map.

\begin{lemma}[Ambient smoothness of Riemannian gradients]\label{lem:ambient-smoothness} Under Assumptions~\ref{ass:regularity-region} and~\ref{ass:objective-regularity}, define $\Lamb :=\beta+C_{\mathrm{II}}G$. Then, for every $i\in[n]$ and $x,y\in B(x^\star,R)$, $\|\rgrad f_i(x)-\rgrad f_i(y)\|\leq \Lamb d(x,y)$, where the gradients are viewed through their ambient representations in $\mathbb{R}^p$. \end{lemma}

The embedded-submanifold formulation provides a concrete common Euclidean space for tracker mixing and allows the required ambient smoothness bound to be derived directly from intrinsic smoothness and boundedness of the second fundamental form. 
The proof mechanism suggests that the embedded formulation can be replaced by a norm-preserving tangent-vector representation into a common linear space, provided suitable reconstruction and representation-variation bounds hold. We retain the embedded formulation in the main theory for clarity and do not develop this abstraction in full generality. Appendix~\ref{app:poincare-representation} verifies these properties for the Poincaré disk used in Section~\ref{sec:experiments} and derives the corresponding representation smoothness constant.

We next consider the intrinsic consensus dynamics. For a configuration $\mathbf x:=(x_1,\ldots,x_n)\in B(x^\star,R)^n$,
define, for each $i\in[n]$,
\begin{equation} \label{eq:pure-consensus-map}   r_i(x):=\sum_{j=1}^{n}W_{ij}\operatorname{Log}_{x_i}(x_j) \in T_{x_i}\mathcal M, \qquad q_i(x):=\operatorname{Exp}_{x_i}\big(\gamma r_i(x)\big),
\end{equation}
where $\gamma>0$ is the consensus step size. The following lemma establishes that the pure-consensus map contracts the squared consensus error for sufficiently small \(\gamma\) under  the local geometric conditions of Assumption~\ref{ass:regularity-region}.

\begin{lemma}[Contraction of the Riemannian consensus map; cf. proof of Theorem~III.2~\cite{sahinoglu2025decentralized}]\label{lem:consensus-contraction} Under Assumptions~\ref{ass:network} and~\ref{ass:regularity-region}, there exist constants $c_\rho>0$, $C_\rho\geq0$, and $\gamma_0>0$, depending only on $W, K_{\min}, K_{\max}$ and $R$, such that, for every  $0<\gamma\leq\gamma_0$ and every configuration \(\mathbf x \in B(x^\star,R)^n \) satisfying the Fr\'echet mean and pure-consensus update conditions of Assumption~\ref{ass:regularity-region},

\begin{equation}\label{eq:consensus-contraction} \sum_{i=1}^n d^2\bigl(q_i(\mathbf{x}),\bar{x}\bigr)\leq\rho_\gamma C^2(\mathbf{x}),\qquad \rho_\gamma:=1-c_\rho\gamma+C_\rho\gamma^2\in[0,1). \end{equation} After possibly reducing $\gamma_0$, $1-\rho_\gamma\geq\frac{c_\rho}{2}\gamma$. \end{lemma}

The specialization of the consensus estimate in \cite[Theorem III.2]{sahinoglu2025decentralized} to the map \eqref{eq:pure-consensus-map}, together with its unsquared consequence, is detailed in Appendix~\ref{app:consensus-contraction}. In particular, $\rho_\gamma$ contracts the squared disagreement, whereas $\sqrt{\rho_\gamma}$ is the corresponding contraction factor for $C(\mathbf{x})$. Together with Lemma~\ref{lem:ambient-smoothness}, this result provides the geometric interface between ambient gradient tracking and intrinsic manifold-valued updates.

\section{Hybrid Riemannian Gradient Tracking and Basic Properties}\label{sec:algorithm}
This section presents H-RGT and establishes the exact ambient tracking identity and projected-direction estimate underlying its convergence analysis.

\subsection{The H-RGT Iteration}\label{subsec:hrgt-iteration} H-RGT resolves the mismatch among agentwise tangent spaces by storing and communicating the tracking variables in the common ambient space $\mathbb{R}^p$ and projecting them onto the current tangent spaces only when forming the primal updates. Consequently, tracker mixing and gradient-difference corrections are performed in $\mathbb{R}^p$, whereas consensus and decision updates remain intrinsic through the logarithmic and exponential maps, eliminating vector transport from the tracking recursion.

\begin{algorithm}[t]
\caption{Hybrid Riemannian Gradient Tracking (H-RGT)}
\label{alg:hrgt}
\begin{algorithmic}[1]
\REQUIRE Step sizes $\eta,\gamma>0$, mixing matrix $W=[W_{ij}]$, and initial points $x_{i,0}\in\mathcal M$ for $i=1,\ldots,n$
\STATE $s_{i,0}\gets \operatorname{grad}f_i(x_{i,0})$ for every agent $i$
\FOR{$t=0,1,2,\ldots$}
    \FORALL{$i=1,\ldots,n$ \textbf{in parallel}}
        \STATE Receive $x_{j,t}$ and $s_{j,t}$ from all $j$ with $W_{ij}>0$
        \STATE $s'_{i,t}\gets \projtan{x_{i,t}}(s_{i,t})$
        \STATE $r_{i,t}\gets \sum_{j=1}^n W_{ij}\operatorname{Log}_{x_{i,t}}(x_{j,t})$
        \STATE $x_{i,t+1}\gets \operatorname{Exp}_{x_{i,t}}\bigl(-\eta s'_{i,t}+\gamma r_{i,t}\bigr)$
    \ENDFOR
    \FORALL{$i=1,\ldots,n$ \textbf{in parallel}}
        \STATE $s_{i,t+1}\gets \sum_{j=1}^n W_{ij}s_{j,t}
        +\operatorname{grad}f_i(x_{i,t+1})-\operatorname{grad}f_i(x_{i,t})$
    \ENDFOR
\ENDFOR
\end{algorithmic}
\end{algorithm}

For each agent $i\in[n]$, let $s_{i,t}\in\mathbb{R}^p$ denote its ambient tracker and define the applied tangent direction by \begin{equation}\label{eq:projected-tracker}
s'_{i,t}:=\projtan{x_{i,t}}(s_{i,t})\in\tansp{x_{i,t}},
\end{equation}
which is the component of the ambient tracker applied to the manifold-valued iterate.

Agent $i$ forms the intrinsic consensus direction and updates its local iterate as
\begin{equation}\label{eq:primal-update}
r_{i,t}:=\sum_{j=1}^n W_{ij}\logm{x_{i,t}}(x_{j,t})\in\tansp{x_{i,t}},
\qquad
x_{i,t+1}:=\expm{x_{i,t}}\bigl(-\eta s'_{i,t}+\gamma r_{i,t}\bigr),
\end{equation}
where $\eta>0$ and $\gamma>0$ are the optimization and consensus step sizes, respectively. The projected tracker $s'_{i,t}$ drives objective reduction, whereas $r_{i,t}$ promotes consensus 
among neighboring iterates.

After computing the new local gradient, agent $i$ updates its ambient tracker as
\begin{equation}\label{eq:tracker-update}
s_{i,t+1}:=\sum_{j=1}^n W_{ij}s_{j,t}+\rgrad f_i(x_{i,t+1})-\rgrad f_i(x_{i,t}),
\qquad
s_{i,0}:=\rgrad f_i(x_{i,0}).
\end{equation}
Since all terms in~\eqref{eq:tracker-update} are represented in the common ambient space $\mathbb{R}^p$, the recursion requires neither vector transport nor an ambient extension of $f_i$.

Algorithm~\ref{alg:hrgt} summarizes H-RGT. At each round, every agent exchanges its current iterate and ambient tracker with its neighbors. Keeping $\eta$ and $\gamma$ separate reflects the distinct optimization and consensus scales in the
convergence analysis.

When $\man=\mathbb{R}^p$, we have $\projtan{x}=I$, $\logm{x}{y}=y-x$, and $\expm{x}{v}=x+v$, so the primal update \eqref{eq:primal-update} reduces to $x_{i,t+1} = (1-\gamma)x_{i,t} + \gamma\sum_{j=1}^n W_{ij}x_{j,t} - \eta s_{i,t}.$

Thus, $\gamma=1$ recovers the standard Euclidean gradient-tracking primal update \cite{qu2017harnessing,nedic2017achieving}. Each communication round exchanges one manifold-valued iterate and one ambient tracker in $\mathbb{R}^p$ per agent. Thus, the ambient representation avoids vector transport in the tracking recursion at the possible cost of communicating a higher-dimensional first-order variable when $p$ substantially exceeds $\dim(\man)$.

\subsection{Exact Ambient Tracking and Error Measures}\label{subsec:tracking-errors} To characterize the tracker dynamics, define the ambient averages
\begin{equation}\label{eq:ambient-averages}
\bar{s}_t:=\frac{1}{n}\sum_{i=1}^n s_{i,t},
\qquad
\bar{g}_t:=\frac{1}{n}\sum_{i=1}^n \rgrad f_i(x_{i,t}),
\end{equation}
where each Riemannian gradient is viewed through its ambient representation in $\mathbb{R}^p$. A key advantage of ambient tracking is that it preserves the exact average-tracking identity of Euclidean gradient tracking. Indeed, summing~\eqref{eq:tracker-update} over $i\in[n]$ and using the double stochasticity of $W$ yields $\bar{s}_{t+1}=\bar{s}_t+\bar{g}_{t+1}-\bar{g}_t$. Since $\bar{s}_0=\bar{g}_0$, we obtain $\bar{s}_t=\bar{g}_t$ for every $t\geq 0$. However, $\bar{g}_t$ generally differs from the aggregate gradient evaluated at any prescribed network iterate because its summands are evaluated at different points. We therefore define the consensus and ambient tracking errors by

\begin{equation}\label{eq:network-errors}
C_t:=C(\mathbf{x}_t),
\qquad
D_t:=\left(\sum_{i=1}^n\|s_{i,t}-\bar{g}_t\|^2\right)^{1/2}.
\end{equation}

$C_t$ measures disagreement among the manifold-valued iterates, while the identity $\bar{s}_t=\bar{g}_t$ ensures that $D_t$ measures disagreement among the ambient trackers and can therefore be controlled through the spectral properties of $W$.

\subsection{Accuracy of the Projected Tracker}\label{subsec:projected-tracker} 

The tangent direction applied by agent $i$ is $s'_{i,t}$, whereas descent of $f$ at $x_{i,t}$ is governed by the aggregate gradient $\operatorname{grad} f(x_{i,t})$. We therefore compare each applied direction $s'_{i,t}$ with $\operatorname{grad} f(x_{i,t})$ by defining the following projected-tracker error:
\begin{equation}\label{eq:projected-tracker-error}
B_t:=\left(\sum_{i=1}^n\|s'_{i,t}-\rgrad f(x_{i,t})\|^2\right)^{1/2}.
\end{equation}
The quantity $B_t$ measures the aggregate discrepancy between the directions used by H-RGT and the corresponding aggregate gradients.

\begin{proposition}[Accuracy of the projected tracker]\label{prop:projected-tracker} Under Assumptions~\ref{ass:regularity-region} and~\ref{ass:objective-regularity}, the projected-tracker error in~\eqref{eq:projected-tracker-error} satisfies \begin{equation}\label{eq:projected-tracker-bound} B_t\leq D_t+2L_{\mathrm{amb}}C_t,\qquad t\geq0. \end{equation} \end{proposition}

\begin{proof} By~\eqref{eq:projected-tracker}, the triangle inequality, and nonexpansiveness of the projection, \begin{align*} B_t &\leq \left(\sum_{i=1}^n\left\|\projtan{x_{i,t}}(s_{i,t}-\bar{g}_t)\right\|^2\right)^{1/2}+\left(\sum_{i=1}^n\left\|\projtan{x_{i,t}}(\bar{g}_t)-\rgrad f(x_{i,t})\right\|^2\right)^{1/2} \\ &\leq D_t+\left(\sum_{i=1}^n\left(\frac{L_{\mathrm{amb}}}{n}\sum_{j=1}^n d(x_{j,t},x_{i,t})\right)^2\right)^{1/2}, \end{align*} where the second inequality follows from $\bar{g}_t=\frac{1}{n}\sum_{j=1}^n\rgrad f_j(x_{j,t})$, $\rgrad f(x_{i,t})=\frac{1}{n}\sum_{j=1}^n\rgrad f_j(x_{i,t})$, and Lemma~\ref{lem:ambient-smoothness}. 
Jensen's and triangle inequalities give 
\begin{equation*} \sum_{i=1}^n\left(\frac{1}{n}\sum_{j=1}^n d(x_{j,t},x_{i,t})\right)^2\leq\frac{1}{n}\sum_{i,j=1}^n d^2(x_{j,t},x_{i,t})\leq4C_t^2. \end{equation*} 
Substitution into the preceding bound proves~\eqref{eq:projected-tracker-bound}. 
\end{proof}

Proposition~\ref{prop:projected-tracker} shows that the projected-direction error introduces no additional state: the effect of the hybrid representation is fully captured by the consensus and tracking errors, $C_t$ and $D_t$.

\section{Main Convergence Results}\label{sec:main-results} This section states the linear and sublinear convergence guarantees for H-RGT under aggregate strong geodesic convexity and geodesic convexity, respectively. Both results are formulated through a common objective--network Lyapunov function and follow from the unified dissipation framework developed in Section~\ref{sec:unified-framework}; the complete proofs are provided in Appendix~\ref{app:main-convergence}.

\subsection{Common Lyapunov Function}\label{subsec:common-lyapunov} Define the summed objective gap, consensus scaling, and common Lyapunov function by
\begin{equation}\label{eq:common-lyapunov}
\Delta_t:=\sum_{i=1}^n\bigl(f(x_{i,t})-f^\star\bigr),
\qquad
\tau_{\eta,\gamma}:=\frac{\eta}{\gamma}+\gamma,
\qquad
\Psi_t:=\Delta_t+u\eta D_t^2+v\tau_{\eta,\gamma}C_t^2,
\end{equation}
where $u,v>0$ are coefficients selected in Theorem~\ref{thm:joint-lyapunov} and shared by both regimes.

The coefficients of $D_t^2$ and $C_t^2$ in $\Psi_t$ reflect the distinct contraction scales of tracking and consensus. The weights $\eta$ and $\tau_{\eta,\gamma}$ allow the respective contractions to absorb the perturbations of orders $\eta D_t^2$ and $(\eta+\gamma^2)C_t^2$ in the objective descent estimate~\eqref{eq:summed-objective-descent}, since $\gamma\tau_{\eta,\gamma}=\eta+\gamma^2$. This scaling permits the same coefficients $u$ and $v$ to be used in both convergence regimes.

\subsection{Strongly Geodesically Convex Objectives}\label{subsec:strongly-convex} We consider the regime in which the aggregate objective $f$ is $\mu$-strongly geodesically convex on $B(x^\star,R)$. The following theorem shows that, under suitably small optimization and consensus step sizes, the common Lyapunov function contracts geometrically.

\begin{theorem}[Linear convergence]\label{thm:linear-convergence} Let $\{x_{i,t},s_{i,t}\}_{t\geq0}$ be generated by H-RGT in Algorithm~\ref{alg:hrgt} under Assumptions~\ref{ass:network}, \ref{ass:regularity-region} and \ref{ass:objective-regularity}, and suppose that the aggregate objective $f$ is $\mu$-strongly geodesically convex on $B(x^\star,R)$ for some $\mu>0$. Then there exist constants $\bar{\gamma},\bar{\alpha},c_{\mathrm{sc}}>0$ such that, for every $0<\gamma\leq\bar{\gamma}$ and $0<\eta\leq\min\{1/(6\beta),\bar{\alpha}\gamma\}$, with $0<c_{\mathrm{sc}}\mu\eta<1$, the Lyapunov function in~\eqref{eq:common-lyapunov} satisfies
\begin{equation}\label{eq:linear-lyapunov}
\Psi_t\leq\bigl(1-c_{\mathrm{sc}}\mu\eta\bigr)^t\Psi_0,
\qquad
t\geq0.
\end{equation}
Consequently, for every $i\in[n]$ and $t\geq0$,
\begin{equation}\label{eq:linear-agentwise}
f(x_{i,t})-f^\star
\leq
\bigl(1-c_{\mathrm{sc}}\mu\eta\bigr)^t\Psi_0,
\qquad
d^2(x_{i,t},x^\star)
\leq
\frac{2}{\mu}\bigl(1-c_{\mathrm{sc}}\mu\eta\bigr)^t\Psi_0,
\end{equation}
and
\begin{equation}\label{eq:linear-network-errors}
C_t^2+D_t^2
\leq
\left(\frac{1}{v\tau_{\eta,\gamma}}+\frac{1}{u\eta}\right)
\bigl(1-c_{\mathrm{sc}}\mu\eta\bigr)^t\Psi_0.
\end{equation}
\end{theorem}

\begin{remark}[Linear convergence of the iterates]\label{rem:linear-iterate-convergence} The squared-distance estimate in~\eqref{eq:linear-agentwise} implies, for every $i\in[n]$, $ d(x_{i,t},x^\star)\leq\sqrt{\frac{2\Psi_0}{\mu}}\bigl(1-c_{\mathrm{sc}}\mu\eta\bigr)^{t/2}$.  Hence, the local iterates converge geometrically to $x^\star$ with contraction factor $\sqrt{1-c_{\mathrm{sc}}\mu\eta}\leq1-\frac{c_{\mathrm{sc}}\mu\eta}{2}$, which remains of order $1-\Theta(\mu\eta)$. \end{remark}

Theorem~\ref{thm:linear-convergence} gives the centralized-order geometric factor $1-\Theta(\mu\eta)$. The network topology and local geometric regularity determine the admissible ranges of $\gamma$ and $\eta$ and hence the achievable contraction factor. Moreover, the agentwise objective gaps and the squared consensus and tracking errors all admit bounds that decay at this same geometric rate.

\subsection{Geodesically Convex Objectives}\label{subsec:convex} We next consider the regime in which the aggregate objective $f$ is geodesically convex on $B(x^\star,R)$. Without strong g-convexity, the dissipation cannot in general be converted into a uniform linear contraction of the Lyapunov function; the following theorem instead establishes reciprocal decay and an agentwise last-iterate objective rate of $\mathcal{O}(1/t)$.

\begin{theorem}[Last-iterate sublinear convergence]\label{thm:sublinear-convergence} Let $\{x_{i,t},s_{i,t}\}_{t\geq0}$ be generated by H-RGT in Algorithm~\ref{alg:hrgt} under Assumptions~\ref{ass:network}, \ref{ass:regularity-region}, and~\ref{ass:objective-regularity}, and suppose that the aggregate objective $f$ is geodesically convex on $B(x^\star,R)$. Then there exist constants $\bar{\gamma},\bar{\alpha}>0$ such that, for any fixed step sizes $0<\gamma\leq\bar{\gamma}$ and $0<\eta\leq\min\{1/(6\beta),\bar{\alpha}\gamma\}$, there exists a constant $K_{\mathrm{cvx}}>0$, independent of $t$, for which
\begin{equation}\label{eq:sublinear-lyapunov}
\Psi_t\leq\frac{K_{\mathrm{cvx}}}{t+1},
\qquad
f(x_{i,t})-f^\star\leq\frac{K_{\mathrm{cvx}}}{t+1},
\qquad
i\in[n],\quad t\geq0.
\end{equation}
Moreover,
\begin{equation}\label{eq:sublinear-network-errors}
C_t^2+D_t^2
\leq
\left(\frac{1}{v\tau_{\eta,\gamma}}+\frac{1}{u\eta}\right)
\frac{K_{\mathrm{cvx}}}{t+1},
\qquad
t\geq0.
\end{equation}
\end{theorem}

\begin{remark}[Optimality without uniqueness]\label{rem:convex-iterate-convergence} 

Theorem~\ref{thm:sublinear-convergence} controls objective gaps rather than distances to minimizers. Without a growth condition such as strong geodesic convexity, it yields no rate for $d(x_{i,t},x^\star)$, even when $x^\star$ is the unique minimizer. Moreover, when $\argmin_{x\in\mathcal M}f(x)$ is not a singleton, the iterates need not approach the particular minimizer $x^\star$ fixed in Section \ref{subsec:problem-formulation}. Compactness of $B(x^\star,R)$ ensures the existence of accumulation points, each of which is optimal; moreover, $C_t\to0$ implies that all agents share the same limit along any convergent subsequence.
\end{remark}

Theorem~\ref{thm:sublinear-convergence} establishes an agentwise last-iterate objective rate of $\mathcal{O}(1/t)$ under aggregate g-convexity, matching the iteration-order dependence of centralized nonaccelerated gradient descent in smooth convex Euclidean optimization. The same Lyapunov estimate yields $C_t^2,D_t^2=\mathcal{O}(1/t)$ and hence $C_t,D_t=\mathcal{O}(1/\sqrt{t})$.

The two rates follow from different closures of the common Lyapunov dissipation: strong g-convexity yields a linear comparison with $\Psi_t$, whereas g-convexity yields the quadratic comparison required for reciprocal decay.

\section{Unified Objective--Network Dissipation Framework}\label{sec:unified-framework} This section develops the common analytical mechanism underlying Theorems~\ref{thm:linear-convergence} and~\ref{thm:sublinear-convergence}. We first derive coupled recursions for the ambient tracking and manifold consensus errors, then establish descent of the summed objective gap, and finally combine these estimates into a unified Lyapunov dissipation inequality.

\subsection{Coupled Tracking and Consensus Recursions}\label{subsec:network-recursions} We begin by quantifying the evolution of the network errors $C_t$ and $D_t$ defined in~\eqref{eq:network-errors}. To represent the optimization forcing in these dynamics, define the aggregate-gradient magnitude by 

\begin{equation}\label{eq:aggregate-gradient-magnitude}
G_t:=\left(\sum_{i=1}^n\|\rgrad f(x_{i,t})\|^2\right)^{1/2}.
\end{equation}
The following proposition shows that the ambient tracking and manifold consensus errors satisfy coupled recursions driven by $G_t$.

\begin{proposition}[Coupled network-error recursions]\label{prop:network-recursions} Let $\{x_{i,t},s_{i,t}\}_{t\geq0}$ be generated by H-RGT in Algorithm~\ref{alg:hrgt} under Assumptions~\ref{ass:network}, \ref{ass:regularity-region}, and~\ref{ass:objective-regularity}. There exist constants $\bar{\gamma},\bar{\alpha},\delta_D,\delta_C,q_{DC},q_{DG},q_C>0$, uniform over the stated step-size region, such that every $0<\gamma\leq\bar{\gamma}$ and $0<\eta\leq\bar{\alpha}\gamma$ yield, for all $t\geq0$,
\begin{align}
D_{t+1}^2
&\leq
(1-\delta_D)D_t^2
+
q_{DC}\bigl(\gamma+L_{\mathrm{amb}}\eta\bigr)^2C_t^2
+
q_{DG}\eta^2G_t^2,
\label{eq:tracking-error-recursion}\\
C_{t+1}^2
&\leq
(1-\delta_C\gamma)C_t^2
+
q_C\frac{\eta^2}{\gamma}\bigl(D_t^2+G_t^2\bigr).
\label{eq:consensus-error-recursion}
\end{align}
\end{proposition}

Proposition~\ref{prop:network-recursions} 
exhibits two contraction scales: tracking has a fixed network-induced margin, whereas consensus contracts at order $\gamma$. 

This separation explains why the two network errors carry different step-size weights, $\eta$ and $\tau_{\eta,\gamma}$, in the Lyapunov function defined in Equation~\eqref{eq:common-lyapunov}. The corresponding unsquared recursions and their derivations are provided in Appendix~\ref{app:network-recursions}.

\subsection{Summed-Objective Descent}\label{subsec:objective-descent} We next derive a one-step descent estimate for the summed objective gap $\Delta_t$. Geodesic convexity of $f$ and double stochasticity of $W$ imply, by Lemma~\ref{lem:first-order-consensus}, that the first-order consensus contribution is nonpositive: 
\begin{equation}
\label{eq:first-order-consensus}
\sum_{i=1}^n\langle\rgrad f(x_{i,t}),r_{i,t}\rangle_{x_{i,t}}\leq0.    
\end{equation}
Meanwhile, Proposition~\ref{prop:projected-tracker} controls the discrepancy between the applied directions and the aggregate gradients. Consequently, the descent generated by $G_t^2$ is perturbed only by the tracking and consensus errors.

\begin{proposition}[Summed-objective descent]\label{prop:objective-descent} Let $\{x_{i,t},s_{i,t}\}_{t\geq0}$ be generated by H-RGT in Algorithm~\ref{alg:hrgt} under Assumptions~\ref{ass:network}, \ref{ass:regularity-region}, and~\ref{ass:objective-regularity}, and suppose that the aggregate objective $f$ is geodesically convex on $B(x^\star,R)$. If $\eta\leq1/(6\beta)$, then the summed objective gap satisfies \begin{equation}\label{eq:summed-objective-descent} \Delta_{t+1}\leq\Delta_t-\frac{\eta}{2}G_t^2+\frac{5\eta}{2} D_t^2+\bigl(10L_{\mathrm{amb}}^2\eta+6\beta\gamma^2\bigr)C_t^2,\qquad t\geq0. \end{equation} \end{proposition}

Proposition~\ref{prop:objective-descent} separates objective decrease from the tracking and consensus perturbations. Combined with the contractions in Proposition~\ref{prop:network-recursions}, these perturbations can be absorbed through the weighted network terms in the Lyapunov function.

\subsection{Unified Lyapunov Dissipation}\label{subsec:unified-dissipation} We combine the objective descent in Proposition~\ref{prop:objective-descent} with the coupled network recursions in Proposition~\ref{prop:network-recursions}. The weights in~\eqref{eq:common-lyapunov} are chosen so that the tracking and consensus contractions absorb the corresponding perturbations in~\eqref{eq:summed-objective-descent}, yielding a dissipation inequality for both regimes.

\begin{theorem}[Unified objective--network dissipation]\label{thm:joint-lyapunov} Let $\{x_{i,t},s_{i,t}\}_{t\geq0}$ be generated by H-RGT in Algorithm~\ref{alg:hrgt} under Assumptions~\ref{ass:network}, \ref{ass:regularity-region}, and~\ref{ass:objective-regularity}, and suppose that the aggregate objective $f$ is geodesically convex on $B(x^\star,R)$. Then there exist fixed coefficients $u,v>0$ and constants $\bar{\gamma},\bar{\alpha},\nu_G,\nu_D,\nu_C>0$, independent of $t$, such that, for every $0<\gamma\leq\bar{\gamma}$ and $0<\eta\leq\min\{1/(6\beta),\bar{\alpha}\gamma\}$, the Lyapunov function in~\eqref{eq:common-lyapunov} satisfies \begin{equation}\label{eq:unified-dissipation} \Psi_{t+1}\leq\Psi_t-Q_t,\qquad Q_t:=\nu_G\eta G_t^2+\nu_D\eta D_t^2+\nu_C(\eta+\gamma^2)C_t^2,\qquad t\geq0. \end{equation} \end{theorem}

Theorem~\ref{thm:joint-lyapunov} implies that $\{\Psi_t\}_{t\geq0}$ is nonincreasing and that $\sum_{t=0}^{T-1}Q_t\leq\Psi_0-\Psi_T\leq\Psi_0$ for every $T\geq1$. Thus, the dissipation simultaneously controls the gradient magnitude across the agents, ambient tracking disagreement, and manifold consensus disagreement. To obtain explicit rates, it remains to compare $Q_t$ with $\Psi_t$ under strong geodesic convexity and geodesic convexity.

\subsection{Closing the Dissipation Inequality}\label{subsec:dissipation-closure} The two convergence regimes differ only in how the summed objective gap is controlled by the gradient component of $Q_t$. Under strong g-convexity, gradient domination gives $G_t^2\geq2\mu\Delta_t$ and leads to a linear comparison between $Q_t$ and $\Psi_t$. Under geodesic convexity, trajectory confinement gives $\Delta_t\leq\sqrt{n}R G_t$, which instead yields a quadratic comparison between $\Psi_t$ and $Q_t$. 

\subsubsection{Strongly geodesically convex objectives}\label{subsubsec:strong-dissipation-closure} Suppose that the aggregate objective $f$ is $\mu$-strongly geodesically convex on $B(x^\star,R)$. By Lemma~\ref{lem:strong-gradient-domination}, $G_t^2\geq2\mu\Delta_t$, while the admissible step-size relation $\eta\leq\bar{\alpha}\gamma$ allows the tracking and consensus components of $Q_t$ to control the corresponding weighted terms in $\Psi_t$. Consequently, there exists a constant $c_{\mathrm{sc}}>0$, independent of $t$, such that \begin{equation}\label{eq:strong-dissipation-closure} Q_t\geq c_{\mathrm{sc}}\mu\eta\Psi_t,\qquad t\geq0. \end{equation}

Combining~\eqref{eq:strong-dissipation-closure} with Theorem~\ref{thm:joint-lyapunov} gives $\Psi_{t+1}\leq(1-c_{\mathrm{sc}}\mu\eta)\Psi_t$ and hence $\Psi_t\leq(1-c_{\mathrm{sc}}\mu\eta)^t\Psi_0$. This establishes the Lyapunov contraction in Theorem~\ref{thm:linear-convergence}; the corresponding agentwise objective, distance, consensus, and tracking bounds follow from strong geodesic convexity and the definition of $\Psi_t$, as detailed in Appendix~\ref{app:main-convergence}.

\subsubsection{Geodesically convex objectives}\label{subsubsec:convex-dissipation-closure} Suppose that the aggregate objective $f$ is geodesically convex on $B(x^\star,R)$. By Lemma~\ref{lem:convex-objective-gap} and the trajectory confinement in Assumption~\ref{ass:regularity-region}, $\Delta_t\leq\sqrt{n}R G_t$. Moreover, Theorem~\ref{thm:joint-lyapunov} gives $\Psi_t\leq\Psi_0$, which allows the squared tracking and consensus components of $\Psi_t^2$ to be controlled by the corresponding terms in $Q_t$. Hence, for every fixed admissible pair $(\eta,\gamma)$, there exists a constant $K_{\mathrm{cvx}}>0$, independent of $t$, such that \begin{equation}\label{eq:convex-dissipation-closure} \Psi_t^2\leq K_{\mathrm{cvx}}Q_t,\qquad t\geq0. \end{equation}

Combining~\eqref{eq:convex-dissipation-closure} with Theorem~\ref{thm:joint-lyapunov} yields $\Psi_{t+1}\leq\Psi_t-\Psi_t^2/K_{\mathrm{cvx}}$. A reciprocal telescoping argument then gives $\Psi_t\leq K_{\mathrm{cvx}}/(t+1)$, as detailed in Appendix~\ref{app:convex-convergence}. This establishes the Lyapunov estimate in Theorem~\ref{thm:sublinear-convergence}, while the agentwise objective and network-error bounds follow from the definition of $\Psi_t$.

The preceding closure arguments complete the derivation of Theorems~\ref{thm:linear-convergence} and~\ref{thm:sublinear-convergence} from the joint Lyapunov inequality in Theorem~\ref{thm:joint-lyapunov}. The detailed derivations of the network recursions, summed-objective descent, Lyapunov-weight selection, and regime-specific closure estimates are provided in the appendix.

\section{Numerical Experiments}\label{sec:experiments}

We evaluate H-RGT on four decentralized optimization problems on the sphere and the Poincaré disk, covering both convexity regimes in Section~\ref{sec:main-results} and geometries of opposite sectional curvature. All experiments involve $n=20$ agents communicating over connected random geometric graphs with Metropolis weights. We report median trajectories over eight independent trials, with shaded regions indicating the interquartile ranges where shown. 

Our baselines include intrinsic decentralized Riemannian gradient descent (D-RGD) with fixed or diminishing steps, parallel-transport-based gradient tracking (PT-GT), and centralized Riemannian gradient descent (RGD) where applicable.
PT-GT retains the intrinsic primal update of H-RGT but replaces common-space tracker mixing with parallel transport between tangent spaces. This isolates the effect of the tracking mechanism while preserving the geometry of the primal dynamics. Step sizes are tuned separately for each decentralized method through pilot experiments and may exceed the conservative sufficient bounds derived in the analysis.

\subsection{Strongly Geodesically Convex Objectives}\label{sec:exp-strongly-convex}

\paragraph{Principal component analysis on the sphere}
We consider decentralized PCA on $\mathbb{S}^{d-1}$ with $d=30$, where $f_i(x)=-\frac12 x^\top A_i x$ and $A_i$ is the local covariance matrix. The aggregate minimizer is a leading eigenvector of $A:=n^{-1}\sum_{i=1}^n A_i$. To study conditioning sensitivity, we vary the eigengap $\delta:=\lambda_1(A)-\lambda_2(A)\in\{0.12,0.30,0.62\}$ while fixing $\lambda_1(A)-\lambda_d(A)=0.8$, yielding a Riemannian Hessian condition number $\kappa=0.8/\delta$ at the minimizer. A positive eigengap ensures local strong g-convexity of the aggregate objective, while heterogeneous local covariance matrices need not yield g-convex objectives on the same region.

\paragraph{Fr\'echet mean estimation on the Poincar\'e disk}
We consider decentralized Fr\'echet mean estimation on $\mathbb{D}^2$ with sectional curvature $-1$, where $f_i(x)=\frac{1}{2m}\sum_{\ell=1}^m d^2(x,y_{i,\ell})$ and $\{y_{i,\ell}\}_{\ell=1}^m$ are local observations. Each local objective is $1$-strongly g-convex. We vary the observation geometry to obtain median condition numbers $\kappa\approx 1.08,2.07,$ and $3.99$ of the aggregate Riemannian Hessian at the minimizer. For both Poincar\'e-disk experiments, we perform tracking through the isometries $\mathcal{I}_x(v)=\lambda_xv$, where $\lambda_x=2/(1-\|x\|^2)$, and recover tangent directions through $\mathcal{I}_x^{-1}$. Appendix~\ref{app:poincare-representation} establishes the corresponding representation smoothness bound and convergence guarantees.

\begin{figure}[t]
    \centering
    \includegraphics[width=\linewidth]{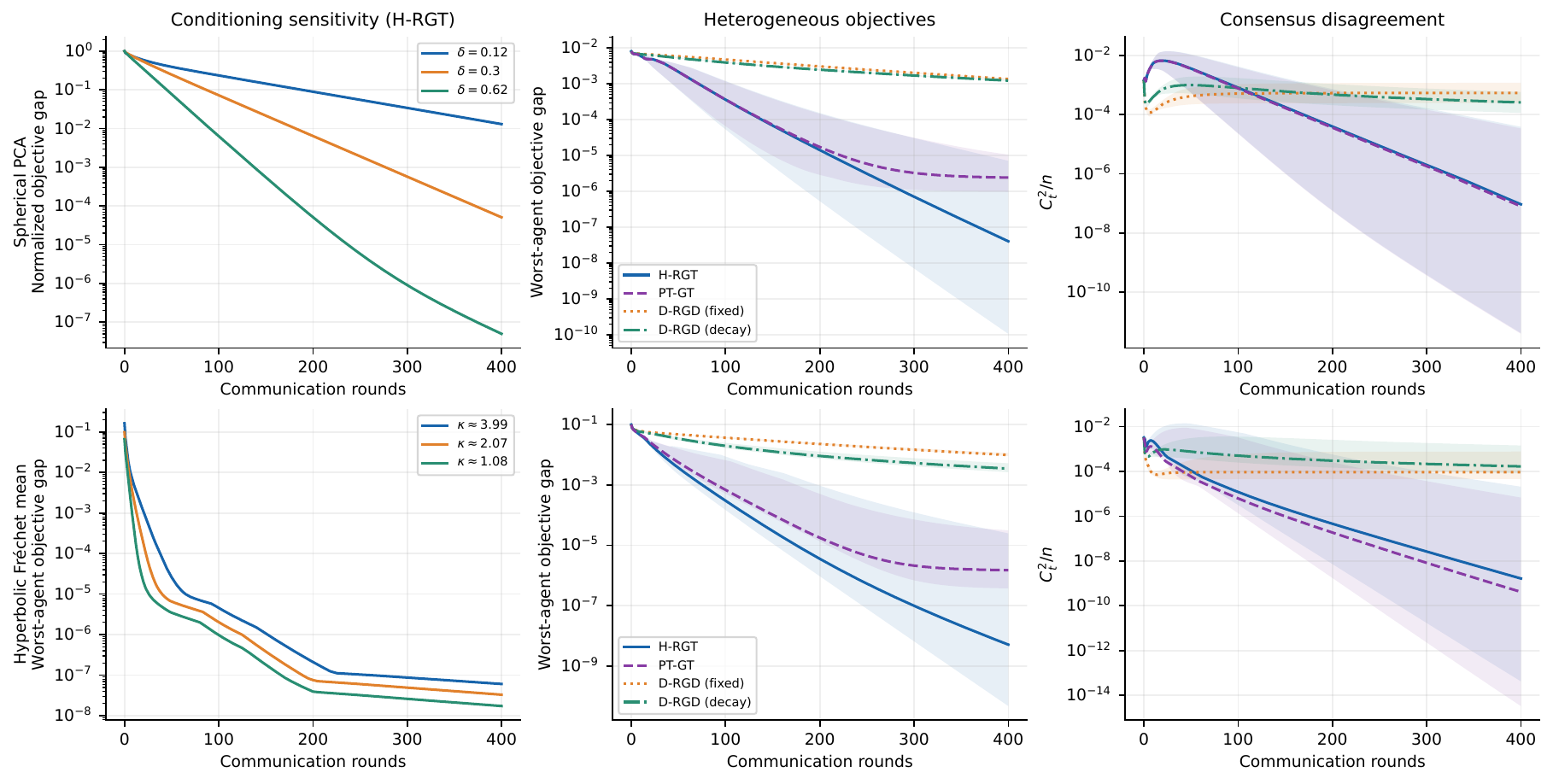}
    \caption{Strongly g-convex experiments: spherical PCA (top) and Poincar\'e Fr\'echet mean estimation (bottom). Left: conditioning sensitivity of H-RGT, with the PCA objective gap normalized by its initial value. Middle: worst-agent objective gap under heterogeneous local objectives. Right: consensus disagreement.}
    \label{fig:strongly-convex-experiments}
\end{figure}

Figure~\ref{fig:strongly-convex-experiments} shows that H-RGT converges faster as the aggregate Hessian becomes better conditioned, corresponding to larger eigengaps in PCA and smaller condition numbers in Fr\'echet mean estimation. The observed geometric decay is consistent with Theorem~\ref{thm:linear-convergence}. Under heterogeneous local objectives, H-RGT continues reducing both the objective gap and consensus disagreement, whereas constant-step D-RGD exhibits an error floor and diminishing-step D-RGD converges more slowly. PT-GT achieves small consensus disagreement but retains optimization errors, highlighting the distinction between consensus and accurate gradient tracking.

\subsection{Geodesically Convex Objectives}\label{sec:exp-convex}

We consider decentralized target localization on $\mathbb{S}^2$ and $\mathbb{D}^2$, where each agent $i$ knows an anchor $z_i$ and an upper bound $a_i$ on its distance to the target. The local objective penalizes violations of this constraint through $f_i(x)=\frac12[d(x,z_i)-a_i]_+^2$, where $[u]_+:=\max\{u,0\}$. We place paired anchors along a common geodesic on opposite sides of $x^\star$, with $d(x^\star,z_i)=a_i\in[0.2,0.5]$, yielding a unique minimizer $x^\star$ with $f^\star=0$. On both manifolds, the local objectives are smooth and g-convex on $B(x^\star,0.6)$. Along the transverse geodesic through $x^\star$, the spherical and hyperbolic laws of cosines yield quadratic growth of distance violations and quartic growth of the aggregate objective, ruling out strong g-convexity.

\begin{figure}[t]
    \centering
    \includegraphics[width=\linewidth]{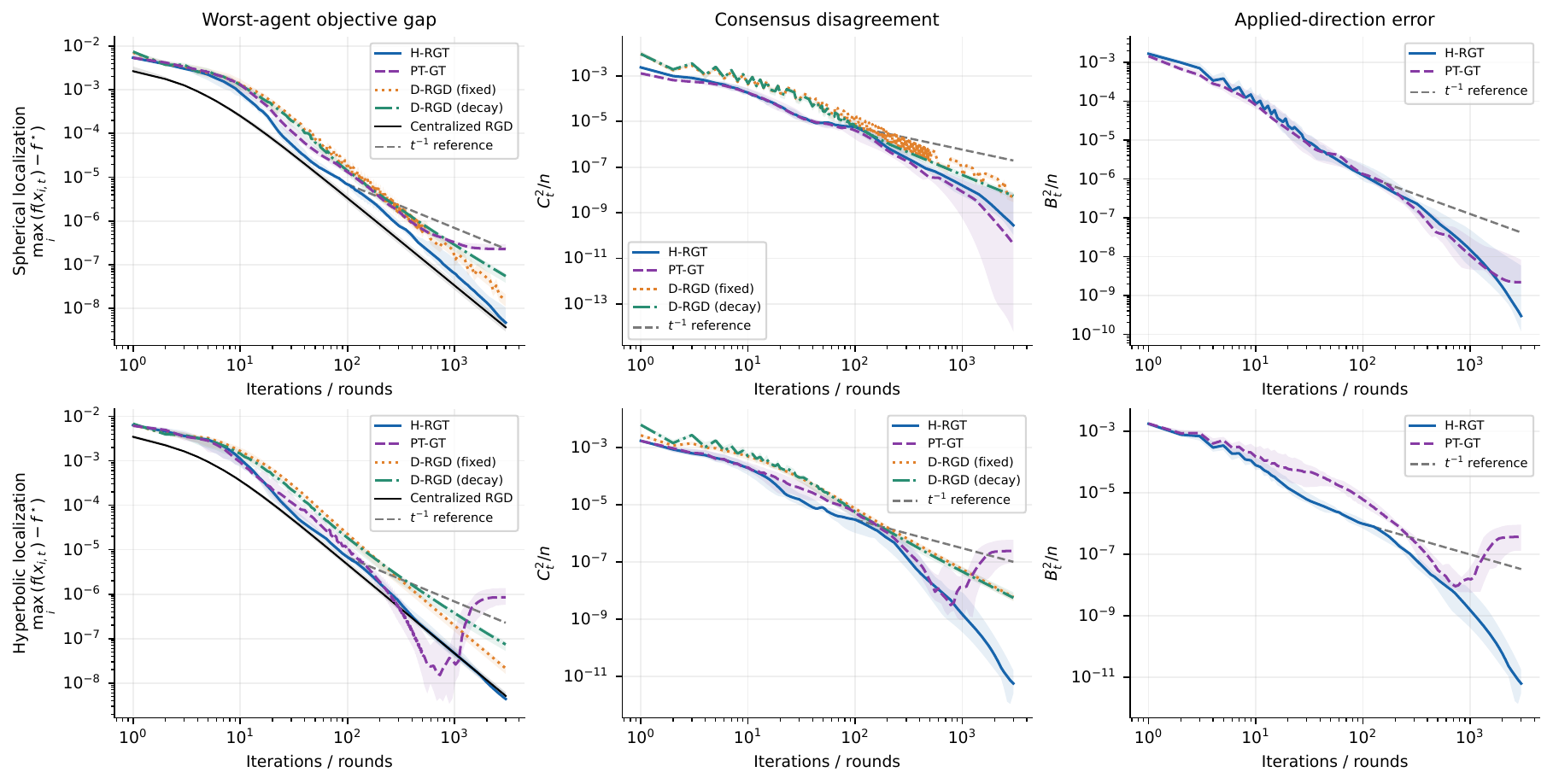}
    \caption{G-convex localization on the sphere (top) and the Poincar\'e disk (bottom). From left to right: worst-agent objective gap, mean squared consensus disagreement, and mean squared applied-direction error. The right column compares the two tracking methods. Gray dashed lines indicate the $t^{-1}$ reference slope.}
    \label{fig:convex-experiments}
\end{figure}

Figure~\ref{fig:convex-experiments} shows that H-RGT achieves objective accuracy comparable to centralized RGD on both manifolds while reducing consensus and applied-direction errors, consistent with the convergence behavior predicted by Theorem~\ref{thm:sublinear-convergence} and Proposition~\ref{prop:projected-tracker}. Both D-RGD variants exhibit slower objective decay over the observed horizon. In spherical localization, PT-GT achieves smaller consensus disagreement than H-RGT at the final iteration but retains substantially larger objective and direction errors, illustrating that accurate consensus alone does not ensure accurate optimization.

\section{Conclusion}\label{sec:conclusion} 

We introduced H-RGT as a hybrid approach to decentralized Riemannian optimization that separates the linear operations required by gradient tracking from the intrinsic geometry of the primal dynamics. Beyond the specific convergence guarantees, the main structural message is that exact first-order tracking need not require transporting auxiliary variables between changing tangent spaces. Our results suggest a broader principle of maintaining such states in a common linear representation whose variation across the manifold can be controlled. The Poincar\'e extension further indicates that this principle is not inherently tied to an ambient Euclidean embedding.

A natural direction is therefore to characterize linear tangent-space representations beyond the embedded-manifold and Poincaré settings, quantify the geometric error induced by their variation, and identify manifold classes admitting useful representations. Such a framework could extend the same principle to other Riemannian algorithms with persistent auxiliary states, including momentum, variance-reduced, and primal–dual methods. Other directions include stochastic gradients, directed or time-varying networks, and adaptive or parameter-free step-size rules.

\appendix
\section{Technical Proofs}\label{sec:appendix} This appendix provides the geometric estimates, network-error recursions, objective-descent argument, Lyapunov-weight construction, and regime-specific closure estimates used in the main analysis.

\subsection{Ambient Representation Bounds}\label{app:ambient-smoothness} 
We first bound the ambient variation of parallel-transported tangent vectors along a minimizing geodesic. Related estimates comparing parallel transport and orthogonal projection appear in~\cite[Theorem~4.1]{li2024zeroth} and~\cite[Lemma~2.8]{sahinoglu2026finite}.

\begin{lemma}[Ambient variation of tangent vectors]\label{lem:ambient-vector-variation}
Under Assumption~\ref{ass:regularity-region}, let $x,y\in B(x^\star,R)$ and $u\in T_x\mathcal{M}$. Then, viewing both vectors in the ambient space $\mathbb{R}^p$, we have
\begin{equation}
\|\Gamma_x^y u-u\|\leq C_{\mathrm{II}}d(x,y)\|u\|.
\end{equation}
\end{lemma}

\begin{proof}
Let $\xi:[0,\ell]\to B(x^\star,R)$ be the unit-speed minimizing geodesic from $x$ to $y$, where $\ell=d(x,y)$, and define $U(s):=\Gamma_x^{\xi(s)}u$. Since $U$ is parallel along $\xi$, the Gauss formula gives
\[
\frac{d}{ds}U(s)=\overline{\nabla}_{\dot{\xi}(s)}U(s)=\mathrm{II}_{\xi(s)}(\dot{\xi}(s),U(s)).
\]
Since parallel transport is an isometry and $\xi$ has unit speed, $\|\frac{d}{ds}U(s)\|\leq C_{\mathrm{II}}\|u\|$. Integrating over $[0,\ell]$ yields the claim.
\end{proof}

\begin{proof}[Proof of Lemma~\ref{lem:ambient-smoothness}]
Fix $i\in[n]$ and $x,y\in B(x^\star,R)$. Inserting the parallel transport of $\operatorname{grad}f_i(y)$ to $T_x\mathcal{M}$ and applying Assumption~\ref{ass:objective-regularity} and Lemma~\ref{lem:ambient-vector-variation} yield
\begin{align*}
\|\operatorname{grad}f_i(x)-\operatorname{grad}f_i(y)\|
&\leq \|\operatorname{grad}f_i(x)-\Gamma_y^x\operatorname{grad}f_i(y)\| \\
&\quad +\|\Gamma_y^x\operatorname{grad}f_i(y)-\operatorname{grad}f_i(y)\| \\
&\leq \beta_i d(x,y)+C_{\mathrm{II}}d(x,y)\|\operatorname{grad}f_i(y)\| \\
&\leq (\beta+C_{\mathrm{II}}G)d(x,y)=L_{\mathrm{amb}}d(x,y).
\end{align*}
\end{proof}

\subsubsection{The Poincar\'e-Disk Representation}
\label{app:poincare-representation}

The embedded formulation in the main text is not essential for the Poincar\'e-disk experiments in Section~\ref{sec:experiments}. Let $\mathbb D^2:=\{x\in\mathbb R^2:\|x\|<1\}$ be equipped with the Poincar\'e metric $g_x(u,v):=\lambda_x^2u^\top v$, where $\lambda_x:=2/(1-\|x\|^2)$. Define the representation and reconstruction maps $\mathcal I_x:\tansppd{x}\to\mathbb R^2$ and $\mathcal R_x:\mathbb R^2\to\tansppd{x}$ by $\mathcal I_x(u):=\lambda_xu$ and $\mathcal R_x(z):=\lambda_x^{-1}z$. These maps satisfy $\|\mathcal I_x(u)\|=\|u\|_x$, $\mathcal R_x\mathcal I_x(u)=u$, and $\|\mathcal R_x(z)\|_x=\|z\|$.

\begin{lemma}[Poincaré representation smoothness]\label{lem:poincare-representation} Let $r:=\sup_{x\in B(x^\star,R)}\|x\|<1$. Then, for every $x,y\in B(x^\star,R)$ and $u\in\tansppd{x}$, \[ \|\mathcal I_y(\ptg{x}{y}u)-\mathcal I_x(u)\|\leq r\,d(x,y)\|u\|_x. \] Consequently, under Assumption~2.3, \[ \|\mathcal I_y(\rgrad f_i(y))-\mathcal I_x(\rgrad f_i(x))\|\leq L_{\mathrm{Poi}}d(x,y),\qquad L_{\mathrm{Poi}}:=\beta+rG. \] \end{lemma}

\begin{proof} Let $\xi:[0,\ell]\to B(x^\star,R)$ be a unit-speed minimizing geodesic from $x$ to $y$, where $\ell=d(x,y)$, and let $U(s):=\ptg{x}{\xi(s)}u$. Define $a(s):=\lambda_{\xi(s)}\dot{\xi}(s)$ and $b(s):=\mathcal I_{\xi(s)}(U(s))=\lambda_{\xi(s)}U(s)$. The Levi--Civita connection of the Poincaré metric gives \[ \dot b(s)=\bigl(\xi(s)a(s)^\top-a(s)\xi(s)^\top\bigr)b(s). \] Since $\xi$ has unit Riemannian speed and $U$ is parallel, $\|a(s)\|=1$ and $\|b(s)\|=\|u\|_x$. Hence, $\|\dot b(s)\|\leq \|\xi(s)\|\|u\|_x\leq r\|u\|_x. $ Integrating over $[0,\ell]$ proves the first estimate. For the second estimate, insert $\mathcal I_y(\ptg{x}{y}\rgrad f_i(x))$, use the isometry of $\mathcal I_y$, and apply Assumption~\ref{ass:objective-regularity} and the first estimate to obtain \[ \begin{aligned} \|\mathcal I_y(\rgrad f_i(y))-\mathcal I_x(\rgrad f_i(x))\| &\leq \|\rgrad f_i(y)-\ptg{x}{y}\rgrad f_i(x)\|_y \\ &\quad+r\,d(x,y)\|\rgrad f_i(x)\|_x \\ &\leq(\beta+rG)d(x,y). \end{aligned} \] \end{proof}

For the Poincaré implementation, H-RGT uses the represented gradients $g_{i,t}^{\mathrm{Poi}}:=\mathcal I_{x_{i,t}}(\rgrad f_i(x_{i,t}))$, initializes $s_{i,0}:=g^{\mathrm{Poi}}_{i,0}$, and updates 
\begin{equation*}
s_{i,t+1}:=\sum_{j=1}^nW_{ij}s_{j,t}+g_{i,t+1}^{\mathrm{Poi}}-g_{i,t}^{\mathrm{Poi}},   
\end{equation*}
while the primal tangent direction is $s'_{i,t}:=\mathcal R_{x_{i,t}}(s_{i,t})$. 
Double stochasticity preserves the exact tracking identity, and the norm-preserving properties of $\mathcal I_x$ and $\mathcal R_x$, together with Lemma~\ref{lem:poincare-representation}, replace the embedding properties used in Proposition~\ref{prop:projected-tracker}. The network and Lyapunov arguments therefore extend after replacing $L_{\mathrm{amb}}$ with $L_{\mathrm{Poi}}$, yielding the same conclusions as Theorems~\ref{thm:linear-convergence} and~\ref{thm:sublinear-convergence} for the Poincaré-disk setting.

\subsection{Update and Consensus Geometry}\label{app:update-consensus-geometry} We record the exponential-map perturbation and intrinsic consensus-direction bounds used in the network and objective recursions. Assumption~\ref{ass:regularity-region} ensures that the associated constants can be chosen uniformly over the H-RGT trajectory.

\begin{lemma}[Uniform perturbation of the exponential map; cf.~\cite{sun2019escaping}, Lemma 4]\label{lem:exp-perturbation}Under Assumption~\ref{ass:regularity-region}, there exists a constant $\Lexp\geq1$, depending only on the sectional-curvature bounds and the diameter of $B(x^\star,R)$, such that, for every $x\in B(x^\star,R)$ and $u,v\in\tansp{x}$ 
belonging to the normal injectivity domain at $x$, with $\expm{x}(u), \expm{x}(v) \in B(x^\star,R)$, we have
\begin{equation}\label{eq:exp-perturbation} d\bigl(\expm{x}(u), \expm{x}(v)\bigr)\leq \Lexp\|u-v\|. \end{equation}  
In particular, Assumption~\ref{ass:regularity-region} ensures that these conditions hold for the H-RGT and pure-consensus update vectors to which this estimate
is applied below.
\end{lemma}

\begin{lemma}[Consensus-direction bound]\label{lem:consensus-direction-bound} Under Assumptions~\ref{ass:network} and~\ref{ass:regularity-region}, let $\mathbf{x}:=(x_1,\ldots,x_n)\in B(x^\star,R)^n$ have Fr\'echet mean $\bar{x}$. Then the consensus directions $r_i(\mathbf{x}):=\sum_{j=1}^nW_{ij}\logm{x_i}(x_j)$ satisfy \begin{equation}\label{eq:consensus-direction-bound} \left(\sum_{i=1}^n\|r_i(\mathbf{x})\|^2\right)^{1/2}\leq2C(\mathbf{x}). \end{equation} \end{lemma}

\begin{proof} By Jensen's inequality we have $ \sum_{i=1}^n\|r_i(\mathbf{x})\|^2\leq\sum_{i,j=1}^nW_{ij}d^2(x_i,x_j).$ Using $d^2(x_i,x_j)\leq2d^2(x_i,\bar{x})+2d^2(x_j,\bar{x})$ and the double stochasticity of $W$, \[ \sum_{i,j=1}^nW_{ij}d^2(x_i,x_j)\leq4\sum_{i=1}^nd^2(x_i,\bar{x})=4C^2(\mathbf{x}). \] Taking square roots proves~\eqref{eq:consensus-direction-bound}. \end{proof}

\subsection{Proof of the Riemannian Consensus Contraction}\label{app:consensus-contraction}

\begin{proof}[Proof of Lemma~\ref{lem:consensus-contraction}] 

Consider the pure-consensus map
$q_i(\mathbf{x})$ in Equation~\eqref{eq:pure-consensus-map}, which coincides with the intrinsic consensus step analyzed in \cite[Theorem~III.2]{sahinoglu2025decentralized}. Under Assumption~\ref{ass:network}, the mixing matrix $W$ is symmetric and doubly stochastic. Moreover, by Assumption~\ref{ass:regularity-region}, all points, minimizing geodesics, and pure-consensus update geodesics involved in the above map remain in the compact strongly geodesically convex ball $B(x^\star,R)$. Hence, the logarithmic maps and the Fr\'echet mean are uniquely defined, and the sectional-curvature-dependent comparison constants required in \cite[Theorem~III.2]{sahinoglu2025decentralized} can be chosen uniformly over this region.

Specializing the one-step estimate in the proof of \cite[Theorem~III.2]{sahinoglu2025decentralized} to the consensus step size $\gamma$ and the configuration $\mathbf{x}$ therefore yields constants $c_\rho>0$ and $C_\rho\geq 0$, depending only on the network and the uniform geometric bounds on $B(x^\star,R)$, such that $\sum_{i=1}^n d^2\bigl(q_i(\mathbf{x}),\bar{x}\bigr)\leq\bigl(1-c_\rho\gamma+C_\rho\gamma^2\bigr)C^2(\mathbf{x})$. 
Define $\rho_\gamma:=1-c_\rho\gamma+C_\rho\gamma^2$. After reducing $\gamma_0>0$ if necessary, $\rho_\gamma\in[0,1)$ and $C_\rho\gamma\leq c_\rho/2$ for every $0<\gamma\leq\gamma_0$, and therefore $ 1-\rho_\gamma=c_\rho\gamma-C_\rho\gamma^2\geq\frac{c_\rho}{2}\gamma$. Taking square roots gives 
\begin{equation*}
 \left(\sum_{i=1}^n d^2\bigl(q_i(\mathbf{x}),\bar{x}\bigr)\right)^{1/2}\leq\sqrt{\rho_\gamma}\,C(\mathbf{x}).    
\end{equation*}

Moreover, $ 1-\sqrt{\rho_\gamma}=\frac{1-\rho_\gamma}{1+\sqrt{\rho_\gamma}}\geq\frac{c_\rho}{4}\gamma$, proving both claims. \end{proof}

\subsection{Proof of Proposition~\ref{prop:network-recursions}}\label{app:network-recursions} We derive unsquared recursions for the ambient tracking and manifold consensus errors and then convert them into the squared bounds in~\eqref{eq:tracking-error-recursion}--\eqref{eq:consensus-error-recursion}.

\begin{lemma}[Ambient tracking recursion]\label{lem:ambient-tracking-recursion} Under the hypotheses of Proposition~\ref{prop:network-recursions}, the ambient tracking error satisfies
\begin{equation}\label{eq:unsquared-tracking-recursion}
D_{t+1}\leq\bigl(\sigma+\Lamb \eta\bigr)D_t+2\Lamb \bigl(\gamma+\Lamb \eta\bigr)C_t+\Lamb \eta G_t,
\qquad t\geq0,
\end{equation}
where $\sigma:=\|W-J\|_2=\sigma_2(W)<1$ and $J:=\frac{1}{n}\mathbf{1}\mathbf{1}^\top$.
\end{lemma}

\begin{proof} Stack the ambient trackers and local gradients as $\mathbf{s}_t:=(s_{1,t},\ldots,s_{n,t})$ and $\mathbf{g}_t:=(\rgrad f_1(x_{1,t}),\ldots,\rgrad f_n(x_{n,t}))$, and let $W$ and $J$ act blockwise through their Kronecker products with $I_p$. The tracking identity $\bar{s}_t=\bar{g}_t$ established in Section~\ref{subsec:tracking-errors} gives $D_t=\|(I-J)s_t\|$. Applying $I-J$ to~~\eqref{eq:tracker-update}, and using $WJ=JW=J$ and the nonexpansiveness of $I-J$ yields 
\begin{align*} D_{t+1} &\leq \|(W-J)(I-J)\mathbf{s}_t\|+\|(I-J)(\mathbf{g}_{t+1}-\mathbf{g}_t)\| \\ &\leq \sigma D_t+\left(\sum_{i=1}^n\|\rgrad f_i(x_{i,t+1})-\rgrad f_i(x_{i,t})\|^2\right)^{1/2} \\ &\leq \sigma D_t+\Lamb \left(\sum_{i=1}^n d^2(x_{i,t+1},x_{i,t})\right)^{1/2}, \end{align*} where the last inequality follows from Lemma~\ref{lem:ambient-smoothness}. Since the H-RGT update curve has length $\|-\eta s'_{i,t}+\gamma r_{i,t}\|$, the triangle inequality, Lemma~\ref{lem:consensus-direction-bound}, and Proposition~\ref{prop:projected-tracker} yield \begin{align*} \left(\sum_{i=1}^n d^2(x_{i,t+1},x_{i,t})\right)^{1/2} &\leq \eta\left(\sum_{i=1}^n\|s'_{i,t}\|^2\right)^{1/2}+\gamma\left(\sum_{i=1}^n\|r_{i,t}\|^2\right)^{1/2} \\ &\leq \eta(B_t+G_t)+2\gamma C_t \\ &\leq \eta D_t+2\bigl(\gamma+\Lamb \eta\bigr)C_t+\eta G_t. \end{align*} 
\end{proof}

\begin{lemma}[Manifold consensus recursion]\label{lem:manifold-consensus-recursion} Under the hypotheses of Proposition~\ref{prop:network-recursions}, the consensus error satisfies
\begin{equation}\label{eq:unsquared-consensus-recursion}
C_{t+1}
\leq
\Lexp\eta D_t
+
\bigl(\sqrt{\rho_\gamma}+2\Lexp\Lamb \eta\bigr)C_t
+
\Lexp\eta G_t,
\qquad
t\geq0.
\end{equation}
\end{lemma}

\begin{proof} Let $q_{i,t}:=q_i(\mathbf{x}_t)=\expm{x_{i,t}}(\gamma r_{i,t})$. Since $\bar{x}_{t+1}$ is the Fr\'echet mean of $\mathbf{x}_{t+1}$, using $\bar{x}_t$ as a comparison point and applying Minkowski's inequality give \begin{align*} C_{t+1} &\leq \left(\sum_{i=1}^n d^2(x_{i,t+1},\bar{x}_t)\right)^{1/2} \leq \left(\sum_{i=1}^n d^2(x_{i,t+1},q_{i,t})\right)^{1/2}+\left(\sum_{i=1}^n d^2(q_{i,t},\bar{x}_t)\right)^{1/2}. \end{align*} Applying Lemma~\ref{lem:exp-perturbation} with $u=-\eta s'_{i,t}+\gamma r_{i,t}$ and $v=\gamma r_{i,t}$ yields $d(x_{i,t+1},q_{i,t})\leq \Lexp\eta\|s'_{i,t}\|$, while Lemma~\ref{lem:consensus-contraction} gives $\left(\sum_{i=1}^n d^2(q_{i,t},\bar{x}_t)\right)^{1/2}\leq\sqrt{\rho_\gamma}C_t$. Therefore, \begin{align*} C_{t+1} &\leq \sqrt{\rho_\gamma}C_t+\Lexp\eta\left(\sum_{i=1}^n\|s'_{i,t}\|^2\right)^{1/2} \\ &\leq \sqrt{\rho_\gamma}C_t+\Lexp\eta(B_t+G_t) \\ &\leq \Lexp\eta D_t+\bigl(\sqrt{\rho_\gamma}+2\Lexp\Lamb \eta\bigr)C_t+\Lexp\eta G_t, \end{align*} where the last inequality follows from Proposition~\ref{prop:projected-tracker}. \end{proof}

\subsubsection{Squared Network Recursions}\label{app:squared-network-recursions} We now convert~\eqref{eq:unsquared-tracking-recursion} and~\eqref{eq:unsquared-consensus-recursion} into the squared bounds~\eqref{eq:tracking-error-recursion}--\eqref{eq:consensus-error-recursion}. The argument uses the fixed tracking margin $1-\sigma>0$, the consensus margin $1-\sqrt{\rho_\gamma}\geq c_\rho\gamma/4$, and a quadratic Young inequality with parameters chosen uniformly over the admissible step-size region.

\begin{proof}[Proof of Proposition~\ref{prop:network-recursions}] Set $\bar{\sigma}:=(1+\sigma)/2<1$ and temporarily impose $\Lamb \eta\leq(1-\sigma)/2$, so that the coefficient $\sigma+\Lamb\eta$ of $D_t$ in~\eqref{eq:unsquared-tracking-recursion} is at most $\bar\sigma$. Squaring both sides of~\eqref{eq:unsquared-tracking-recursion} and applying the inequality $(az+b)^2\leq\frac{1+a^2}{2}z^2+\frac{1+a^2}{1-a^2}b^2$, valid for $0\leq a<1$, with $a=\bar{\sigma}$, $z=D_t$, and $b=2L_{\rm amb}(\gamma+L_{\rm amb}\eta)C_t+L_{\rm amb}\eta G_t$, and then $(c+d)^2\leq2c^2+2d^2$
to the two terms of $b$, yields
\begin{equation*}
D_{t+1}^2\leq(1-\delta_D)D_t^2+q_{DC}\bigl(\gamma+\Lamb \eta\bigr)^2C_t^2+q_{DG}\eta^2G_t^2,
\end{equation*}
where
\[
\delta_D:=\frac{1-\bar{\sigma}^2}{2},
\qquad
\kappa_D:=\frac{1+\bar{\sigma}^2}{1-\bar{\sigma}^2},
\qquad
q_{DC}:=8\kappa_D \Lamb ^2,
\qquad
q_{DG}:=2\kappa_D \Lamb ^2.
\]

For the consensus recursion, Lemma~\ref{lem:consensus-contraction} gives $\sqrt{\rho_\gamma}\leq1-\frac{c_\rho}{4}\gamma$. Temporarily imposing $\eta\leq c_\rho\gamma/(16\Lexp\Lamb )$ therefore ensures that  the coefficient $a_\gamma:=\sqrt{\rho_\gamma}+2\Lexp\Lamb\eta$ of $C_t$ in~\eqref{eq:unsquared-consensus-recursion} satisfies $a_\gamma\leq\bar a_\gamma:=1-\frac{c_\rho}{8}\gamma$, where $c_\rho\gamma/8\in(0,1/2]$ since $\rho_{\gamma}\ge0$. Applying the same quadratic inequality to~\eqref{eq:unsquared-consensus-recursion} with $a=a_{\gamma}$ and $z=C_t$ and using $(D_t+G_t)^2\leq2D_t^2+2G_t^2$ yield
\begin{equation*}
C_{t+1}^2\leq(1-\delta_C\gamma)C_t^2+q_C\frac{\eta^2}{\gamma}\bigl(D_t^2+G_t^2\bigr),
\end{equation*}
where $\delta_C:=c_\rho/16$ and $q_C:=32\Lexp^2/c_\rho$.

Finally, choose $\bar{\gamma}\leq\gamma_0$, where $\gamma_0$ is the constant in Lemma~\ref{lem:consensus-contraction}, and $\bar{\alpha}>0$ such that $\bar{\alpha}\leq c_\rho/(16\Lexp\Lamb )$ and $\Lamb \bar{\alpha}\bar{\gamma}\leq(1-\sigma)/2$. Then every $0<\gamma\leq\bar{\gamma}$ and $0<\eta\leq\bar{\alpha}\gamma$ satisfies the restrictions imposed above. The resulting tracking and consensus inequalities prove Proposition~\ref{prop:network-recursions}. \end{proof}

\subsection{Proof of Proposition~\ref{prop:objective-descent}}\label{app:objective-descent} We first establish the favorable first-order interaction between intrinsic consensus and the aggregate objective and then derive the summed-objective descent estimate.

\begin{lemma}[Consensus interaction]\label{lem:first-order-consensus} Under Assumptions~\ref{ass:network} and~\ref{ass:regularity-region}, suppose that the aggregate objective $f$ is geodesically convex on $B(x^\star,R)$. Then, for every configuration $\mathbf{x}:=(x_1,\ldots,x_n)\in B(x^\star,R)^n$, the intrinsic consensus directions $r_i(\mathbf{x}):=\sum_{j=1}^nW_{ij}\logm{x_i}(x_j)$ satisfy $\sum_{i=1}^n\langle\rgrad f(x_i),r_i(\mathbf{x})\rangle_{x_i}\leq0$. \end{lemma}

\begin{proof} Geodesic convexity of $f$ gives $\langle\rgrad f(x_i),\logm{x_i}(x_j)\rangle_{x_i}\leq f(x_j)-f(x_i)$ for every $i,j\in[n]$. Multiplying by $W_{ij}\geq0$ and summing over $i$ and $j$, we obtain $\sum_{i=1}^n\langle\rgrad f(x_i),r_i(\mathbf{x})\rangle_{x_i}\leq\sum_{i,j=1}^nW_{ij}\bigl(f(x_j)-f(x_i)\bigr)=0$, where the equality follows from the double stochasticity of $W$. \end{proof}

\begin{proof}[Proof of Proposition~\ref{prop:objective-descent}] Define $g_{i,t}:=\rgrad f(x_{i,t})$, $e_{i,t}:=s'_{i,t}-g_{i,t}$, and $v_{i,t}:=-\eta s'_{i,t}+\gamma r_{i,t}=-\eta(g_{i,t}+e_{i,t})+\gamma r_{i,t}$. Since $f=\frac{1}{n}\sum_{i=1}^n f_i$ and each $f_i$ is $\beta_i$-smooth, Assumption~\ref{ass:objective-regularity} implies that $f$ is $\beta$-smooth on $B(x^\star,R)$: $\|\rgrad f(y)-\ptg{x}{y}\rgrad f(x)\|_y \leq \beta d(x,y) $.

Applying the Riemannian descent inequality to $f(x_{i,t+1})=f(\expm{x_{i,t}}(v_{i,t}))$, summing over $i\in[n]$, and invoking Lemma~\ref{lem:first-order-consensus} yield \begin{equation}\label{eq:preliminary-objective-descent} \Delta_{t+1}\leq\Delta_t-\eta G_t^2-\eta\sum_{i=1}^n\langle g_{i,t},e_{i,t}\rangle_{x_{i,t}}+\frac{\beta}{2}\sum_{i=1}^n\|v_{i,t}\|^2. \end{equation} By Cauchy--Schwarz and Young's inequality, $-\eta\sum_{i=1}^n\langle g_{i,t},e_{i,t}\rangle_{x_{i,t}}\leq\eta G_tB_t\leq\frac{\eta}{4}G_t^2+\eta B_t^2$. Moreover, using $\|a+b+c\|^2\leq3\|a\|^2+3\|b\|^2+3\|c\|^2$ and Lemma~\ref{lem:consensus-direction-bound}, \begin{equation}\label{eq:update-direction-bound} \sum_{i=1}^n\|v_{i,t}\|^2\leq3\eta^2G_t^2+3\eta^2B_t^2+3\gamma^2\sum_{i=1}^n\|r_{i,t}\|^2\leq3\eta^2G_t^2+3\eta^2B_t^2+12\gamma^2C_t^2. \end{equation}

Substituting~\eqref{eq:update-direction-bound} and the preceding mixed-term estimate into~\eqref{eq:preliminary-objective-descent}, and using $\eta\leq1/(6\beta)$, yield \begin{equation}\label{eq:objective-descent-with-projected-error} \Delta_{t+1}\leq\Delta_t-\frac{\eta}{2}G_t^2+\frac{5\eta}{4}B_t^2+6\beta\gamma^2C_t^2. \end{equation} Proposition~\ref{prop:projected-tracker} gives $B_t^2\leq2D_t^2+8\Lamb ^2C_t^2$; substituting this bound into~\eqref{eq:objective-descent-with-projected-error} yields~\eqref{eq:summed-objective-descent}. \end{proof}

\subsection{Proof of Theorem~\ref{thm:joint-lyapunov}}\label{app:joint-lyapunov} 
\begin{proof}We combine the summed-objective descent in Proposition~\ref{prop:objective-descent} with the network recursions in Proposition~\ref{prop:network-recursions} and select the coefficients $u,v>0$ and a common admissible step-size region. The identity $\gamma\tau_{\eta,\gamma}=\eta+\gamma^2$ aligns the weighted consensus contraction with the two consensus perturbations in~\eqref{eq:summed-objective-descent}.

Multiplying~\eqref{eq:tracking-error-recursion} by $u\eta$ and~\eqref{eq:consensus-error-recursion} by $v\tau_{\eta,\gamma}$, and adding the resulting inequalities to~\eqref{eq:summed-objective-descent}, give
\begin{align}
\Psi_{t+1}-\Psi_t
\leq{}&
-\left(\frac{\eta}{2}-u q_{DG}\eta^3-vq_C\tau_{\eta,\gamma}\frac{\eta^2}{\gamma}\right)G_t^2
\nonumber\\
&+\left(\frac52\eta-u\delta_D\eta+vq_C\tau_{\eta,\gamma}\frac{\eta^2}{\gamma}\right)D_t^2
\nonumber\\
&+\left(10\Lamb ^2\eta+6\beta\gamma^2+u q_{DC}\eta\bigl(\gamma+\Lamb \eta\bigr)^2-v\delta_C\gamma\tau_{\eta,\gamma}\right)C_t^2.
\label{eq:combined-lyapunov-difference}
\end{align}

Choose $u,v>0$ such that $u\delta_D\geq5$ and $v\delta_C\geq2\max\{10\Lamb^2,6\beta\}$. For any $\bar\alpha,\bar\gamma>0$, every pair $0<\gamma\leq\bar\gamma$ and $0<\eta\leq\bar\alpha\gamma$ satisfies $\tau_{\eta,\gamma}\eta/\gamma=\eta^2/\gamma^2+\eta\leq\bar\alpha^2+\bar\alpha\bar\gamma$,
$\eta^2\leq(\bar\alpha\bar\gamma)^2$, and $\eta(\gamma+\Lamb\eta)^2\leq(1+\Lamb\bar\alpha)^2\bar\gamma^2(\eta+\gamma^2)$. Substituting these bounds into~\eqref{eq:combined-lyapunov-difference} shows that the coefficients of $G_t^2$, $D_t^2$, and $C_t^2$ become negative, with explicit margins,
once $\bar\alpha$ and $\bar\gamma$ satisfy
\begin{equation}\label{eq:lyapunov-parameter-selection}
vq_C\bigl(\bar\alpha^2+\bar\alpha\bar\gamma\bigr)\leq\frac18,
\qquad
uq_{DG}(\bar\alpha\bar\gamma)^2\leq\frac18,
\qquad
uq_{DC}\bigl(1+\Lamb\bar\alpha\bigr)^2\bar\gamma^2\leq\frac{v\delta_C}{4}.
\end{equation}

Such $\bar\alpha,\bar\gamma$ can be obtained in the following way: with $u$ and $v$ fixed, first reduce $\bar\alpha$ to control the $\bar\alpha^2$ term, and then reduce $\bar\gamma$ to control the remaining $\bar\alpha\bar\gamma$ and $\bar\gamma^2$ terms. We further reduce $\bar\alpha$ and $\bar\gamma$, if necessary, so that the step-size restrictions of Proposition~\ref{prop:network-recursions} hold. Using~\eqref{eq:lyapunov-parameter-selection} together with the choices of $u$ and $v$ yields
\begin{equation}\label{eq:joint-lyapunov-descent}
\Psi_{t+1}-\Psi_t\leq-\frac{\eta}{4}G_t^2-2\eta D_t^2-\frac{v\delta_C}{4}(\eta+\gamma^2)C_t^2.
\end{equation}

Finally, further impose $\eta\leq1/(6\beta)$. Defining $\nu_G:=1/4$, $\nu_D:=2$, and $\nu_C:=v\delta_C/4$, inequality~\eqref{eq:joint-lyapunov-descent} becomes $\Psi_{t+1}\leq\Psi_t-\nu_G\eta G_t^2-\nu_D\eta D_t^2-\nu_C(\eta+\gamma^2)C_t^2=\Psi_t-Q_t$, which proves Theorem~\ref{thm:joint-lyapunov}. 
\end{proof}

\subsection{Proofs of the Main Convergence Theorems}\label{app:main-convergence} We now derive Theorems~\ref{thm:linear-convergence} and~\ref{thm:sublinear-convergence} from the joint Lyapunov inequality in Theorem~\ref{thm:joint-lyapunov}. The two proofs differ only in the relation used to control the summed objective gap $\Delta_t$ by the gradient component of the dissipation.

\subsubsection{Strongly Geodesically Convex Objectives}\label{app:strongly-convex-convergence} Suppose that the aggregate objective $f$ is $\mu$-strongly geodesically convex on $B(x^\star,R)$. We first establish the gradient-domination bound used to control the objective component of $\Psi_t$.

\begin{lemma}[Gradient domination under strong geodesic convexity]\label{lem:strong-gradient-domination} If the aggregate objective $f$ is $\mu$-strongly geodesically convex on $B(x^\star,R)$, then the quantities defined in~\eqref{eq:common-lyapunov} and~\eqref{eq:aggregate-gradient-magnitude} satisfy $G_t^2\geq2\mu\Delta_t$ for $t\geq0$. \end{lemma}

\begin{proof} Strong geodesic convexity with $y=x^\star$ gives
\begin{align}
f(x)-f^\star&\leq-\langle\rgrad f(x),\logm{x}(x^\star)\rangle_x-\frac{\mu}{2}d^2(x,x^\star)\\ 
&\leq\|\rgrad f(x)\|_x d(x,x^\star)-\frac{\mu}{2}d^2(x,x^\star)\leq\frac{1}{2\mu}\|\rgrad f(x)\|_x^2.    
\end{align}
Applying this inequality at $x=x_{i,t}$ and summing over $i\in[n]$ yields $\Delta_t\leq G_t^2/(2\mu)$. \end{proof}

\begin{lemma}[Strong dissipation closure]\label{lem:strong-dissipation-closure} Under the hypotheses of Theorem~\ref{thm:linear-convergence}, possibly reduce the admissible constants so that $\bar{\gamma}\leq1$ and $\mu\bar{\alpha}\leq1$. Then there exists $c_{\mathrm{sc}}>0$, independent of $t$, such that $Q_t\geq c_{\mathrm{sc}}\mu\eta\Psi_t$.
\end{lemma}

\begin{proof} Lemma~\ref{lem:strong-gradient-domination} gives $\nu_G\eta G_t^2\geq2\nu_G\mu\eta\Delta_t$. Moreover, $\eta\leq\bar{\alpha}\gamma$, $\mu\bar{\alpha}\leq1$, and $\bar{\gamma}\leq1$ imply $\mu\eta\leq1$ and $ \mu\eta\tau_{\eta,\gamma}=\frac{\mu\eta^2}{\gamma}+\mu\eta\gamma\leq\eta+\gamma^2$. Hence, \[ \nu_D\eta D_t^2\geq\frac{\nu_D}{u}\mu\eta\bigl(u\eta D_t^2\bigr), \qquad \nu_C(\eta+\gamma^2)C_t^2\geq\frac{\nu_C}{v}\mu\eta\bigl(v\tau_{\eta,\gamma}C_t^2\bigr). \] Combining with the definition of $Q_t$ yields $c_{\mathrm{sc}}:=\min\{2\nu_G,\nu_D/u,\nu_C/v\}$. \end{proof}

\begin{proof}[Proof of Theorem~\ref{thm:linear-convergence}] Combining Theorem~\ref{thm:joint-lyapunov} with Lemma~\ref{lem:strong-dissipation-closure} gives $\Psi_{t+1}\leq(1-c_{\mathrm{sc}}\mu\eta)\Psi_t$ and hence $\Psi_t\leq(1-c_{\mathrm{sc}}\mu\eta)^t\Psi_0$. Since $x^\star$ is a global minimizer, $f(x_{i,t})-f^\star\geq0$ for every $i\in[n]$, and therefore $f(x_{i,t})-f^\star\leq\Delta_t\leq\Psi_t$. Moreover, $\rgrad f(x^\star)=0$ and strong geodesic convexity give $f(x_{i,t})-f^\star\geq\frac{\mu}{2}d^2(x_{i,t},x^\star)$, so $d^2(x_{i,t},x^\star)\leq\frac{2}{\mu}\Psi_t$. Finally, the definition of $\Psi_t$ yields $D_t^2\leq\Psi_t/(u\eta)$ and $C_t^2\leq\Psi_t/(v\tau_{\eta,\gamma})$. Substituting the geometric bound on $\Psi_t$ proves all claims. \end{proof}

\subsubsection{Geodesically Convex Objectives}\label{app:convex-convergence} Suppose that the aggregate objective $f$ is geodesically convex on $B(x^\star,R)$. We first bound the summed objective gap by the aggregate-gradient magnitude across the agents using the trajectory confinement in Assumption~\ref{ass:regularity-region}.

\begin{lemma}[Objective-gap bound under geodesic convexity]\label{lem:convex-objective-gap} Under Assumption~\ref{ass:regularity-region}, suppose that the aggregate objective $f$ is geodesically convex on $B(x^\star,R)$. Then the quantities defined in~\eqref{eq:common-lyapunov} and~\eqref{eq:aggregate-gradient-magnitude} satisfy $\Delta_t\leq\sqrt{n}R G_t $.
\end{lemma}

\begin{proof} Geodesic convexity of $f$ gives $f(x_{i,t})-f^\star\leq-\langle\rgrad f(x_{i,t}),\logm{x_{i,t}}(x^\star)\rangle \leq d(x_{i,t},x^\star)\|\rgrad f(x_{i,t})\|_{x_{i,t}} \leq R\|\rgrad f(x_{i,t})\|_{x_{i,t}}$, where the last inequality follows from Assumption~\ref{ass:regularity-region}. Summing over $i\in[n]$ and applying Cauchy--Schwarz yield $\Delta_t\leq R\sum_{i=1}^n\|\rgrad f(x_{i,t})\|_{x_{i,t}}\leq\sqrt{n}R G_t$. 
\end{proof}

\begin{lemma}[Convex closure]\label{lem:convex-dissipation-closure} Under the hypotheses of Theorem~\ref{thm:sublinear-convergence}, for every fixed admissible step-size pair $(\eta,\gamma)$, there exists a constant $K_{\mathrm{cvx}}>0$, independent of $t$, such that $\Psi_t^2\leq K_{\mathrm{cvx}}Q_t$. 
\end{lemma}

\begin{proof} 
Theorem~\ref{thm:joint-lyapunov} gives $\Psi_t\leq\Psi_0$. Since each component of $\Psi_t$ is nonnegative, we have $(u\eta D_t^2)^2\leq\Psi_0u\eta D_t^2$ and $(v\tau_{\eta,\gamma}C_t^2)^2\leq\Psi_0v\tau_{\eta,\gamma}C_t^2$. Hence, using $(a+b+c)^2\leq3(a^2+b^2+c^2)$ and Lemma~\ref{lem:convex-objective-gap}, \[ \Psi_t^2\leq3nR^2G_t^2+3\Psi_0u\eta D_t^2+3\Psi_0v\tau_{\eta,\gamma}C_t^2. \] Since $\eta+\gamma^2=\gamma\tau_{\eta,\gamma}$, comparison with the definition of $Q_t$ (see Eq.~\eqref{eq:unified-dissipation}) gives
\[ K_{\mathrm{cvx}}:=3\max\left\{\frac{nR^2}{\nu_G\eta},\frac{\Psi_0u}{\nu_D},\frac{\Psi_0v}{\nu_C\gamma}\right\}. \] \end{proof}

\begin{proof}[Proof of Theorem~\ref{thm:sublinear-convergence}]
Theorem~\ref{thm:joint-lyapunov} and Lemma~\ref{lem:convex-dissipation-closure} yield $0\leq\Psi_{k+1}\leq\Psi_k-\Psi_k^2/K_{\mathrm{cvx}}$, which in particular implies $\Psi_0\leq K_{\mathrm{cvx}}$. Fix $t\geq 0$. If $\Psi_t=0$, the claimed bounds hold trivially. Otherwise, for every $0\leq k<t$, monotonicity of $\Psi_k$ yields
\[
\frac{1}{\Psi_{k+1}}-\frac{1}{\Psi_k}
=\frac{\Psi_k-\Psi_{k+1}}{\Psi_k\Psi_{k+1}}
\geq\frac{\Psi_k}{K_{\mathrm{cvx}}\Psi_{k+1}}
\geq\frac{1}{K_{\mathrm{cvx}}}.
\]
Summing over $k=0,\ldots,t-1$ gives $\Psi_t^{-1}\geq\Psi_0^{-1}+t/K_{\mathrm{cvx}}\geq(t+1)/K_{\mathrm{cvx}}$, and hence $\Psi_t\leq K_{\mathrm{cvx}}/(t+1)$. Since $f(x_{i,t})-f^\star\leq\Delta_t\leq\Psi_t$ for every $i\in[n]$, $D_t^2\leq\Psi_t/(u\eta)$, and $C_t^2\leq\Psi_t/(v\tau_{\eta,\gamma})$, all claims follow.
\end{proof}

\newpage

\section*{Acknowledgments}
The authors gratefully acknowledge support from the National Science Foundation under Awards ECCS-2240788 and ECCS-2442321 (CAREER).

\section*{Disclosure on AI Use}
The authors used OpenAI's ChatGPT to assist with manuscript preparation, literature searches, examination of mathematical derivations, and the development and refinement of numerical experiments and visualization code. The authors assume responsibility for all content.

\bibliographystyle{siamplain}
\bibliography{refs}
\end{document}